\documentclass[11pt,a4paper]{article}
\usepackage[T1]{fontenc}
\usepackage{lmodern}
\usepackage[margin=26mm,headheight=14pt]{geometry}
\usepackage{amsmath,amssymb,amsthm,mathtools}
\usepackage{microtype,fancyhdr,xcolor}
\definecolor{ink}{HTML}{153D54}
\usepackage[colorlinks=true,linkcolor=ink,citecolor=ink,urlcolor=ink,
  bookmarksnumbered=true,hypertexnames=false,
  pdftitle={Global stability for individual Godbersen inequalities},
  pdfauthor={Daniel Hug and Maud Szusterman}]{hyperref}
\IfFileExists{utxsyc.fd}{%
\DeclareSymbolFont{cardsuits}{U}{txsyc}{m}{n}
\DeclareMathSymbol{\varclubsuit}{\mathord}{cardsuits}{112}
\DeclareMathSymbol{\varspadesuit}{\mathord}{cardsuits}{115}
}{\let\varspadesuit\spadesuit\let\varclubsuit\clubsuit}
\newtheorem{theorem}{Theorem}
\newtheorem{lemma}{Lemma}
\newcommand{\R}{\mathbb R}
\newcommand{\vol}{\operatorname{Vol}}
\newcommand{\ii}{\imath}
\newcommand{\jj}{\jmath}
\newcommand{\ap}{a_0,\ldots,a_p}
\newcommand{\bp}{b_0,\ldots,b_p}
\newcommand{\ca}{C_{\mathbf a}}
\newcommand{\ma}{\binom{n}{n-a_0,\ldots,n-a_p}}
\newcommand{\mbb}{\binom{n}{n-b_0,\ldots,n-b_p}}
\newcommand{\vac}{v^{(2p)}_{a_0+c_0,\ldots,a_p+c_p,b_1,\ldots,b_p}}
\newcommand{\mc}{\binom{n-b_0}{n-a_0-c_0,\ldots,n-a_p-c_p}}
\newcommand{\sumc}{\sum_{c_0+\cdots+c_p=b_0}}
\newcommand{\reading}[2]{#2}
\newtheorem{proposition}{Proposition}
\newtheorem{corollary}{Corollary}
\newcommand{\bm}{d_{BM}}
\newcommand{\conv}{\operatorname{conv}}
\newcommand{\E}{\mathbb E}
\newcommand{\Prob}{\mathbb P}
\newcommand{\ee}{\mathbf e}

\allowdisplaybreaks[1]
\renewcommand{\thesection}{\Roman{section}}

\makeatletter
\newcommand{\headsection}{\thesection/}

\renewcommand{\@seccntformat}[1]{\csname head#1\endcsname\enspace}
\makeatother

\title{Global stability for individual Godbersen inequalities}

\author{Daniel Hug  and Maud Szusterman}
\date{31 December 2026}
\begin{document}
\maketitle
\vspace{-1.6em}
\pdfbookmark[1]{Introduction}{intro}

\begin{abstract}
We establish global stability estimates for the classical
Godbersen inequalities and their higher-order generalizations.
For a convex body $A\subseteq\R^n$ and $1\leq k\leq n/2$,
let $\delta_k$ denote the relative deficit in Godbersen's inequality
$V_n(A[k],-A[n-k])\leq\binom nk |A|$.
We show that the Banach--Mazur distance of $A$ from a simplex
is at most $1+Cn\delta_k^{1/k}$ (where $C>0$ is a universal constant).
More generally, for the higher-order Godbersen inequality with
multiplicities $(a_0,\ldots,a_p)$ and relative deficit $\delta$,
we obtain the bound $1+Cn\delta^{1/r}$, where $r=\min_i a_i>0$.
The exponent is optimal for each fixed list of multiplicities,
and the linear dependence on $n$ is also optimal.
Moreover, denoting by $s$ the number of occurrences of the
smallest multiplicity $r$, in the list of multiplicities, we show that
\[
 \limsup_{\delta\downarrow0}
 \frac{d_{BM}(A,S_n)-1}{\delta^{1/r}}
 =\left(\frac{n}{sr}\right)^{1/r}.
\]
This upper limit is realized by truncated simplices.


\end{abstract}

\section*{Introduction}

Simplices arise as extremizers in a number of sharp inequalities
in convex geometry. A classical example is the Rogers--Shephard
inequality \cite{RS}, which provides an upper bound on the volume
of the difference body of a convex body in terms of its own volume.
More precisely, for any convex body $A\subseteq\R^n$, $n\geq2$,
one has
\[
 |A-A|\leq\binom{2n}{n}|A|,
\]
with equality if and only if $A$ is an $n$-simplex. Here $|A|$ denotes the volume of $A$ and $A-A$ is the Minkowski sum of $A$ and $-A$. 
A stability version of this characterization was established
by B\"or\"oczky \cite[Theorem~1]{Bor}, who proved that (the logarithm of) the Banach--Mazur distance to simplices is upper bounded by 
$$
\delta_{RS}(A)
 :=1-\frac{|A-A|}{\binom{2n}n |A|},
$$
the deficit in the Rogers--Shephard inequality, 
in a linear way, i.e. $d_{BM}(A,S_n) -1 \leq C_n \delta_{RS}(A)$, where $C_n$ is a constant. Here we assume that $|A|>0$. 

By multilinearity of mixed volumes, $|A-A|$ can be expanded, and the Rogers--Shephard inequality then rewrites:
\[
 \sum_{j=0}^n\binom nj V_n(A[j],-A[n-j])
 \leq\binom{2n}{n}|A|.
\]
The Rogers--Shephard inequality can thus be viewed as a
weighted average of the Godbersen inequalities
\begin{equation}
 V_n(A[k],-A[n-k])\leq\binom nk |A|,
 \qquad 1\leq k\leq n-1.
 \label{eq:intro-godbersen}
\end{equation}
Other such averages were established by Artstein-Avidan and
Putterman \cite[Theorem~4 and Corollary~5]{AAP},
prior to the resolution of Godbersen's conjecture.
Godbersen inequalities were recently established in full generality by
Kotrbat\'y and Mouamine \cite{KM26}.
The characterization of simplices as the only equality cases
among convex bodies was subsequently completed in
\cite{FPS26,FKMW26}.
The purpose of the present paper is to derive quantitative versions
of this characterization.
More precisely, if a convex body nearly attains equality in a
single Godbersen inequality, how close must it be to a simplex?
How does the answer depend on the index $k$?

Here are notations we shall reuse throughout, provided the convex body $A\subset\R^n$ is clear from the context:
\[
 v_j=v_{n-j}=V_n(A[j],-A[n-j]),\qquad
 v_0=\vol_n(A)=|A|,\qquad
 \delta_j=\delta_j(A)=1-\frac{v_j}{\binom nj v_0}.
\]
Thus $\delta_j$ is the relative deficit in the $j$th Godbersen
inequality. Since $\delta_k=\delta_{n-k}$, we may assume that
$k\leq n/2$.
Let $S_n$ be an $n$-simplex. Recall that the Banach--Mazur distance
$\bm(A,S_n)$ is the least $\lambda\geq1$ such that
$S\subseteq A\subseteq x+\lambda S$ for some $n$-simplex $S$
and some $x\in\R^n$.
We show in Theorem~\ref{thm:main} that
\[
 \bm(A,S_n)-1\leq C\,n\,\delta_k^{1/k},
 \qquad 1\leq k\leq n/2,
\]
for some universal $C>0$.
The estimate holds for any value of the deficit.
The exponent $1/k$ is best possible for each $n$ and $k$,
and the linear dependence on $n$ is also optimal.

To see why the index $k$ matters, let us consider an example
to which we shall return several times throughout the paper.
Cut off a vertex of $S_n$ by a hyperplane parallel to the
opposite facet, removing a simplex homothetic to $S_n$ with
ratio $t$, and denote the resulting truncated simplex by $A_t$.
For $1\leq k<n/2$ we show in Appendix~\ref{sec:local} that,
as $t\downarrow0$,
\[
 \bm(A_t,S_n)-1\sim t,\qquad
 \delta_k(A_t)\sim\frac{k}{n}t^k.
\]
If $k=n/2$, we similarly have $\delta_k(A_t)\sim t^k$.
Thus, in dimension $n\geq5$, the same truncation gives a deficit
of order $t$ in the first Godbersen inequality and of order $t^2$
in the second. More generally, this example shows that the
exponent $1/k$ in our stability estimate cannot be improved.

Since the deficit $\delta_{RS}(A)$ in the Rogers--Shephard
inequality is a weighted average of the Godbersen deficits $\delta_j$:
\[
 \delta_{RS}(A)
 =\sum_{j=0}^n\frac{\binom nj^2}{\binom{2n}n}\,\delta_j(A),
 \qquad\text{ with } \delta_0=\delta_n=0,
\]
we see that, for fixed $n$, a small deficit in the Rogers-Shephard inequality
 forces all the $\delta_j$ to be small.
In the present paper we only assume that one of these deficits
is small, so that the known stability results for the
Rogers-Shephard inequality \cite{Bor,BGG} do not directly apply.

\medskip
\noindent\textit{Higher-order Godbersen inequalities.}
Our results extend to the higher-order Godbersen inequalities
conjectured by Schneider \cite{SchMix} and independently by
Kotrbat\'y \cite{Kot}, and recently established, together with
their equality cases, in \cite{FPS26,FKMW26}.

Let $p\geq1$ and let $a_0,\ldots,a_p$ be non-negative integers
summing to $pn$.
Write $\Delta_p$ for the diagonal embedding of $\R^n$ into
$(\R^n)^p$ and $\ii_j$ for the embedding into the $j$th
coordinate block.
The higher-order Godbersen inequality with multiplicities
${\mathbf a}=(\ap)$ states that
\[
 v^{(p)}_{\ap}
 :=\frac{(pn)!}{(n!)^p}V_{pn}
 \bigl(-\Delta_p A[a_0],\ii_1 A[a_1],\ldots,\ii_p A[a_p]\bigr)
 \leq\ca v_0^p,
 \qquad
 \ca=\ma.
\]
As usual, a multinomial coefficient with a negative lower
index is understood to be zero.

If $a_i>n$ for some $i$, then both sides of this inequality
vanish. Assuming that $a_i\leq n$ for all $i$, if one of the
multiplicities is zero, all the remaining ones must be equal
to $n$, and so (by a projection formula for mixed volumes) equality holds for every convex body.
Moreover, whenever one of the multiplicities equals $n$,
the inequality reduces, by the projection formula, to a
Godbersen inequality of lower order.
We may therefore restrict our attention to the case where
\[
 1\leq\min_{0\leq i\leq p}a_i
 \leq\max_{0\leq i\leq p}a_i\leq n-1.
\]
Under this assumption, equality holds if and only if $A$
is a simplex \cite{FPS26,FKMW26}.

Put $r=\min_{0\leq i\leq p}a_i$ and denote by
\[
 \delta^{(p)}_{\ap}(A)
 =1-\frac{v^{(p)}_{\ap}}{\ca v_0^p}
\]
the relative deficit in the corresponding higher-order
Godbersen inequality.
We shall abbreviate it as $\delta$ whenever the convex body $A$ is fixed and there is no ambiguity on $p$ or on the list of multiplicities $(\ap)$ considered.
Note that for $p=1$, we thus have the two notations: $\delta^{(1)}_{k,n-k}(A)=\delta_k(A)$ (we shall use the shorter one).

Our main result, Theorem~\ref{thm:main}, states that
\[
 \bm(A,S_n)-1\leq Cn\delta^{1/r}
\]
for a universal constant $C<15$.
The exponent $1/r$ is optimal for each fixed list of multiplicities.
In particular, for $p=1$, we recover
the exponent $1/\min\{k,n-k\}$ for the classical case.

Any centrally symmetric convex body $A$ satisfies
$\bm(A,S_n)\geq n$.
Since $\delta\leq1$, the coefficient of $\delta^{1/r}$ in a
global stability estimate must therefore be at least $n-1$.
For fixed $n$ and a fixed list of multiplicities, however,
the sharp asymptotic coefficient can be considerably smaller.
Denoting by $s=\#\{i:a_i=r\}$ the number of occurrences of the
smallest multiplicity, we prove in Theorem~\ref{thm:local} that
\[
 \limsup_{\delta\downarrow0}
 \frac{\bm(A,S_n)-1}{\delta^{1/r}}
 =\left(\frac{n}{sr}\right)^{1/r}.
\]
Here the upper limit is taken over convex bodies with positive
deficit, for fixed $n$ and fixed multiplicities $(\ap)$.
Remarkably, the same family of truncated simplices $A_t$
realizes this upper limit for every list of multiplicities.
Indeed, as $t\downarrow0$,
\[
 \delta^{(p)}_{\ap}(A_t)\sim\frac{rs}{n}t^r.
\]
In the classical case with $k=n/2$, we have $s=2$,
so that the sharp asymptotic coefficient equals one.

\medskip
\noindent\textit{From equality to stability.}
In I/ we recall the proof of the equality case following
\cite{FPS26}.
The idea is to show that $\delta=0$ forces $\delta_1=0$.
In II/ we follow this proof step by step, estimating
quantitatively how much we loose when using monotonicity of
mixed volumes. This gives a first stability estimate,
with the same exponent $1/2^{n-1}$ for all lists of multiplicities.

To improve this estimate, we separate the argument into two steps.
Let $q(A)$ be the Minkowski measure of asymmetry of $A$, i.e.,
the least $\lambda\geq1$ for which a translate of $\lambda A$
contains $-A$.
In III/ we show that
\[
 \bm(A,S_n)-1
 \leq\frac{45}{16}\bigl(n-q(A)\bigr)
 \leq\frac{45}{16}\,n\delta_1.
\]
It thus remains to estimate $\delta_1$ in terms of $\delta$.

In II/B/, the inclusion $\Delta_{p+1}A\subseteq A^{p+1}$
is used with $n$ variable arguments.
Even the sharper quantitative monotonicity estimate established
in Theorem~\ref{thm:rel} would then only give the exponent $1/n$.
In IV/ we return to the first inclusion used in I/B/, for which
we can choose the number of variable arguments to be $r$.
We also replace the square of $v^{(p)}_{\ap}$ by a product of
two mixed volumes.
By a suitable choice of the multiplicities in the second factor,
we obtain the estimate
\[
 \delta_1\leq5\delta^{1/r}.
\]
For $r=1,2$ one can take $1$ rather than $5$.
In particular, for $n\ge 4$, we have $\delta_1^2\leq\delta_2$ 
(see Appendix~\ref{sec:reuse}).
The sharp local stability estimates are established in
Appendix~\ref{sec:local}.
Finally, in Appendix~\ref{sec:lattice} we provide a proof of
the relative first variation inequality underlying
Theorem~\ref{thm:rel}, using lattice point counting arguments.
This inequality may also be of independent interest.

\medskip
\vspace{1cm}
\noindent{\large\textbf{Contents}}\par
\newcommand{\entryline}[2]{\noindent\hyperref[#1]{#2}\dotfill\pageref{#1}\par}
\entryline{sec:equality}{I/ The equality case in Godbersen's inequalities}
\entryline{sec:stab}{II/ From equality to stability}
\entryline{sec:end}{III/ Minkowski asymmetry and distance to a simplex}
\entryline{sec:optimal}{IV/ Global stability with the optimal exponent}
\entryline{sec:reuse}{Appendix A. A sharp comparison of the first two classical deficits}
\entryline{sec:local}{Appendix B. The sharp local Banach--Mazur constant}
\entryline{sec:lattice}{Appendix C. Relative first variation via lattice point counts}

\medskip
\vspace{1cm}
\noindent\textbf{Use of artificial intelligence.}
OpenAI's ChatGPT was used in developing all arguments from Section III onward, for
checking calculations and for drafting the manuscript.
Anthropic's Claude was used to check arguments in a preliminary draft.

\medskip
\vspace{1cm}
\noindent\textbf{Acknowledgments.}
The second author acknowledges financial support from the French National Research Agency (ANR) under grant ANR-22-EXES-0013. We thank the organizers of Convex Geometry in Florence 2026, where this work began. The second author also thanks Mohamed A. Mouamine and Eli Putterman for bringing (respectively) \cite{vH23,FGM} to her attention, which helped obtain certain preliminary stability estimates.

\clearpage

\section{The equality case in Godbersen's inequalities}\label{sec:equality}
\subsection{The classical inequalities}\label{sec:eqA}
The following result, which characterizes simplices as the only
equality cases in Godbersen's inequalities, was obtained independently by F.~Fry\v{s}, J.~Kotrbat\'y, M.~A.~Mouamine and S.~Wang,
and by O.~Friedland, E.~Putterman and M.~Szusterman.
\begin{theorem}[{\cite[Theorem 3]{FPS26},
                 \cite[Theorem 1.2]{FKMW26}}]
Let $A\subseteq\R^n$ be a convex body.
Let $1\leq k\leq n-1$ and assume that equality holds in
\begin{equation}
 V_n(A[k],-A[n-k])\leq\binom nk\vol_n(A).
 \tag{$G_k$}\label{Gk}
\end{equation}
Then $A$ is an $n$-simplex.
\end{theorem}

\noindent\textit{Recalling the proof from \cite{FPS26}.} 
For $1\leq k\leq n-1$, denote $\delta_k=\delta_k(A)$  the relative
deficit in $(G_k)$, i.e.
\[
 \delta_k=1-\frac{V_n(A[k],-A[n-k])}{\binom nk\vol_n(A)}
 =1-\frac{v_k}{\binom nk v_0}
\]
It suffices to prove that $\delta_k=0\Rightarrow\delta_1=0$.
Indeed, by monotonicity of mixed volumes,
\[
 V_n(-A,A[n-1])\leq q(A)\vol_n(A)\leq n\vol_n(A),
\]
where $q(A)$ denotes the Minkowski measure of asymmetry of $A$ (see \cite[Section~8]{Bor}).
Thus, $\delta_1=0$ implies $q(A)=n$, which is known to
characterize simplices (see \cite[Section 2]{Sch09}).

To this aim, we pass to $\R^{2n}$ (like in \cite{KM26}) and use monotonicity
of $V(\cdot)$ and projection formulas. We also need $(G^{(2)}_{a,b,c})$,
the Godbersen inequalities of order $p=2$ (with $a+b+c=2n$):
\[
 v^{(2)}_{a,b,c}=\binom{2n}{n}
 V_{2n}(-\Delta A[a],\ii_1 A[b],\ii_2 A[c])
 \leq\binom n{n-a,n-b,n-c}v_0^2 \quad \tag{$G^{(2)}_{a,b,c}$}
\]
where $\imath_1, \imath_2, \Delta$ denote the block coordinate embeddings and the diagonal embedding from $\R^n$ into $\R^{2n}$.

If $s\in\{1,\ldots,n-1\}$, then from
$\Delta A\subseteq A^2=\ii_1A+\ii_2A$ we deduce:
\begin{align*}
v_sv_k&=\binom{2n}{n}V_{2n}(\Delta A[s],-\Delta A[n-s],
 \ii_1A[k],\ii_2A[n-k])\\
&\leq\binom{2n}{n}V_{2n}(A^2[s],-\Delta A[n-s],
 \ii_1A[k],\ii_2A[n-k])\\
&=\sum_{j=0}^s\binom sj\binom{2n}{n}
 V_{2n}(-\Delta A[n-s],\ii_1A[k+s-j],\ii_2A[n-k+j])\\
&=\sum_{j=0}^s\binom sj v^{(2)}_{n-s,k+s-j,n-k+j} \leq\sum_{j=0}^s\binom sj\binom n{s,k-j,n-k-s+j}v_0^2\\
&=\binom ns\sum_{j=0}^s\binom sj\binom{n-s}{k-j}v_0^2
 =\binom ns\binom nk v_0^2.
\end{align*}
Choosing $s=k$ yields $v_k^2\leq(\binom nk v_0)^2$.
Hence equality in $(G_k)$ implies equality in all above inequalities,
in particular in the $(G^{(2)}_{a,b,c})$ for
$\{a,b,c\}=\{n-k,n-k+j,2k-j\}$, $0\leq j\leq k$.
Since $v_k=v_{n-k}$, equality in $(G_k)$ also implies equality in the
$(G^{(2)}_{a,b,c})$ for
$\{a,b,c\}=\{k,n-j,n-k+j\}$, $0\leq j\leq n-k$.
Say $k\leq n-k$.
Taking $j=k-1$ and $j=1$ in these two families gives
\[
 v^{(2)}_{n-1,k+1,n-k}=n\binom{n-1}{k}v_0^2,
 \qquad
 v^{(2)}_{n-1,k,n-k+1}=n\binom{n-1}{k-1}v_0^2.
\]
Hence (taking $s=1$ in the above computation)
\begin{align*}
 v_1v_k&=\binom{2n}{n}V_{2n}(\Delta A,-\Delta A[n-1],
 \ii_1 A[k],\ii_2 A[n-k])\\
 &\leq v^{(2)}_{n-1,k+1,n-k}+v^{(2)}_{n-1,k,n-k+1}
 =n\binom nk v_0^2.
\end{align*}
But the fact that $\delta_k=0$ implies that the inequality in the middle is an equality, by propagation of equality under monotonicity in the Alexandrov--Fenchel inequality, see \cite[Proposition 11]{FPS26} or
\cite[Lemma 2.10]{FKMW26} (the two proofs rely on the equality case in the Alexandrov--Fenchel inequality \cite[Theorem 7.4.2]{Sch}). Hence $v_1 v_k=n\binom nk v_0^2$, and
simplifying by $v_k=\binom nk v_0>0$ yields $\delta_1=0$ and thus $q(A)=n$, as desired.

\subsection{The higher-order inequalities}\label{sec:eqB}
Fix $a_0>0,\ldots,a_p>0$ integers such that $\max a_i<n$
and $a_0+\cdots+a_p=pn$. As in \cite{FPS26}, we shall denote
\[
 v^{(p)}_{\ap}=\frac{(np)!}{(n!)^p}V_{pn}
 (-\Delta_p A[a_0],\ii_1 A[a_1],\ldots,\ii_p A[a_p]).
\]
The higher-order Godbersen inequality, conjectured by Schneider \cite[p.~537]{SchMix} and independently by Kotrbat\'y \cite[Conjecture~1.3]{Kot}, says that
\[
 v^{(p)}_{\ap}\leq\ma v_0^p.
 \tag{$G^{(p)}_{\ap}$}\label{eq:higher_godbersen}
\]
If $a_i>n$ for some $i$, then both sides vanish. If $a_i\leq n$ for all $i$
and $a_0\leq a_1\leq\cdots<a_{p-q+1}=\cdots=a_p=n$
(in particular, $a_0+\cdots+a_{p-q}=(p-q)n$ in that case)
then by the projection formula
$(G^{(p)}_{\ap})$ and $(G^{(p-q)}_{a_0,\ldots,a_{p-q}})$
are equivalent (and have the same equality cases). If $a_i\leq n$ for all $i$ and say $a_0=0$, then
$a_1=\cdots=a_p=n$, in which case $(G^{(p)}_{0,n[p]})$
holds with equality, for all $A$. Therefore we can assume
$ 0<\min_j a_j\leq\max_j a_j\leq n-1.$ ($\heartsuit$)
In \cite{FKMW26} and \cite{FPS26}, it is proven that, assuming that
$A\subseteq\R^n$ is a convex body (and assuming $(\heartsuit)$), that equality in $(G^{(p)}_{\ap})$
 only holds if $A$ is an $n$-simplex.

Let us recall some lines of the proof of the equality case quickly, following \cite{FPS26}.
Denote $\delta^{(p)}_{\ap}$ the relative deficit in the higher-order Godbersen inequality $(G^{(p)}_{\ap})$, i.e.
\[
 \delta^{(p)}_{\ap}=1-\frac{v^{(p)}_{\ap}}{\ca v_0^p}
 \qquad\text{with }\ca=\ma, \text{ and  } v_0=\text{Vol}_n(A).
\]
As in the classical case recalled above, the aim is to prove that
$ \delta^{(p)}_{\ap}=0\,\Rightarrow\,\delta_1=0,$
which implies that the Minkowski measure of asymmetry $q(A)=n$, and
hence that $A$ is a simplex.

To make use of our assumption $\delta^{(p)}_{\ap}=0$,
we need to pass to $\R^{2pn}$. There, the inclusion useful to us
is (22) from \cite{FPS26}, namely
\[
 -\Delta_{p,0} A\subseteq-\Delta_{2p} A+\jj_1 A+\cdots+\jj_p A
 \tag{$\diamondsuit$}\label{eq:first-inclusion}
\]
where $(\ii_1,\ldots,\ii_p,\jj_1,\ldots,\jj_p)$ are the $2p$ block
coordinate embeddings of $\R^n$ into $\R^{\reading{pn}{2pn}}$ ; where $ \Delta_{p,1}=\jj_1+\cdots+\jj_p,\,
 \Delta_{p,0}=\ii_1+\cdots+\ii_p$ 
and $\Delta_{2p}=\Delta_{p,0}+\Delta_{p,1}$ is the usual diagonal embedding $\Delta_{2p} : \R^n \to \R^{2pn}$. Observe that, for any convex $A\subset \R^n$, the convex sets $\Delta_{p,0} A, \imath_1 A, ... , \imath_p A$ are all contained in the $pn$-dimensional subspace $E_0=\R^{pn}\times \{0_{np}\}$.

Imitating the above calculations (in classical case) which derived that
$v_sv_k\leq\binom nk\binom ns v_0^2$
[without just multiplying $(G_s)$ and $(G_k)$, but via using some higher-order $(G^{(2)}_{a,b,c})$], and using the projection formula (since $\imath_1 A,..., \imath_p A, \Delta_{p,0} A\subset E_0$, and since $b_0+...+b_p=pn=\dim(E_0)$ and $P_{E_0^{\perp}}\circ \Delta_{2p}=\Delta_{p,1}$): for any two tuples of integers $(\ap),(\bp)$, each summing to $pn$:
\begin{align*}
 &v^{(p)}_{\ap}v^{(p)}_{\bp}\\
 &\quad\overset{(*)}{=} \,\binom{2pn}{pn}\frac{((pn)!)^2}{(n!)^{2p}}
 V_{2pn}\big(-\Delta_{p,0}A[b_0],\ii_1 A[b_1],\ldots,\ii_p A[b_p],\\
 &\hspace{58mm} -\Delta_{2p}A[a_0],\jj_1 A[a_1],\ldots,\jj_p A[a_p]\big)\\
 &\quad\leq\binom{2pn}{pn}\frac{((pn)!)^2}{(n!)^{2p}}
 V_{2pn}\big((-\Delta_{2p} A+\jj_1 A+\cdots+\jj_p A)[b_0],\\
 &\hspace{30mm} \ii_1 A[b_1],\ldots, \ii_p A[b_p], -\Delta_{2p} A [a_0], ...,\jj_p A[a_p]\big)\\
 &\quad\overset{(\varspadesuit)}{=}\sumc\binom{b_0}{c_0,\ldots,c_p}\vac\\
 &\quad\leq\binom n{b_0}\binom{b_0}{n-b_1,\ldots,n-b_p}
 \sumc\binom{b_0}{c_0,\ldots,c_p}\mc v_0^{2p}\\
 &\quad\overset{(\clubsuit)}{=}\mbb\ma v_0^{2p}
\end{align*}
where the first inequality is by the inclusion ($\diamondsuit$) and monotonicity of $V(\cdot)$, the second inequality is by summing the higher-order Godbersen inequalities $(G^{(2p)}_{a_0+c_0,...,a_p+c_p,b_1,...,b_p})$ ; where $(*)$ is by the projection formula (with the space $E_0$, as detailed before), with $(\varspadesuit)$ by multilinearity, and with $(\clubsuit)$ simply by (multinomial) Vandermonde identity.
Other than reproving that
\[
 v^{(p)}_{\ap}v^{(p)}_{\bp}\leq\mbb\ma v_0^{2p}
\]
(which is readily deduced just multiplying $(G^{(p)}_{\ap})$
and $(G^{(p)}_{\bp})$), the above calculation shows that
in case equality holds in $(G^{(p)}_{\ap})$ and in $(G^{(p)}_{\bp})$
then equality must also hold in the higher-order Godbersen inequalities used in the above computation (second inequality), namely in the :
\[
 \vac\leq\binom n{b_0}\binom{b_0}{n-b_1,\ldots,n-b_p}\mc v_0^{2p}.
\]

Hence picking $(\bp)=(\ap)$, we find that $\delta^{(p)}_{\ap}=0$ implies that
\begin{equation*}
 v^{(2p)}_{a_0+c_0,\ldots,a_p+c_p,a_1,\ldots,a_p}
 =\binom n{a_0}\binom{a_0}{n-a_1,\ldots,n-a_p}
 \binom{n-a_0}{n-a_0-c_0,\ldots,n-a_p-c_p}v_0^{2p}
 \tag{$\heartsuit$}
\end{equation*}
for any $(c_0,\ldots,c_p)\in\{0,\ldots,n\}^{p+1}$ summing to $a_0$.

And by symmetry (since $v^{(p)}_{\ap}=v^{(p)}_{a_{\sigma(0)},\ldots,a_{\sigma(p)}}$
for any $\sigma\in\mathfrak S_{p+1}$) we also get that, for any $1\leq\ell\leq p$,
\begin{equation*}
\begin{aligned}
 &v^{(2p)}_{a_0+c_0,\ldots,a_p+c_p,a_0,\ldots,a_{\ell-1},a_{\ell+1},\ldots,a_p}\\
 &\quad=\binom n{a_\ell}
 \binom{a_\ell}{n-a_0,\ldots,n-a_{\ell-1},n-a_{\ell+1},\ldots,n-a_p}
 \binom{n-a_\ell}{n-a_0-c_0,\ldots,n-a_p-c_p}v_0^{2p}
\end{aligned}
\tag{$\clubsuit$}
\end{equation*}
for any $(c_0,\ldots,c_p)\in\{0,\ldots,n\}^{p+1}$ summing to $a_\ell$.

Picking $c_0=1$, $c_1=n-a_1-1$ and $c_j=n-a_j$ ($2\leq j\leq p$)
in $(\heartsuit)$ gives (after dividing by $v_0^{p-1}$)
\[
 v^{\reading{((p+1)n)}{(p+1)}}_{a_0+1,n-1,a_1,\ldots,a_p}
 =\ma(n-a_0)v_0^{p+1}.
\]
Similarly, picking $c_\ell=1$, $c_0=n-a_0-1$ and $c_j=n-a_j$
($j\neq0,\ell$) in $(\clubsuit)$ gives, after division of both sides
by $v_0^{p-1}$ :
\[
 v^{\reading{((p+1)n)}{(p+1)}}_{n-1,a_0,\ldots,a_{\ell-1},a_\ell+1,a_{\ell+1},\ldots,a_p}
 =\ma(n-a_\ell)v_0^{p+1}.
\]
Summing these $p+1$ equalities one deduces that
(under the assumption $\delta^{(p)}_{\ap}=0$)
\[
 \sum_{j=0}^p w_j
 =\ma\left(\sum_{j=0}^p(n-a_j)\right)v_0^{p+1}
 =n\ca v_0^{p+1}
 \tag{$\spadesuit$}\label{eq:spadesuit}
\]
where $w_0=v^{\reading{((p+1)n)}{(p+1)}}_{n-1,a_0+1,a_1,\ldots,a_p}, \quad 
 w_p=v^{\reading{((p+1)n)}{(p+1)}}_{n-1,a_0,\ldots,a_{p-1},a_p+1} $ and where (for $1\leq j\leq p-1$) :
\[
 w_j=v^{\reading{((p+1)n)}{(p+1)}}_{n-1,a_0,\ldots,a_{j-1},a_j+1,a_{j+1},\ldots,a_p} \, \cdot
\]

Now we imitate the argument of A) again, and work in $\R^{(p+1)n}$
from the inclusion
\[
 \Delta A:=\Delta_{p+1}A\subseteq\ii_0 A+\cdots+\ii_p A=A^{p+1}
\]
where $\ii_0,\ldots,\ii_p$ now denote the $(p+1)$ block coordinate embeddings
(of $\R^n$ into $\R^{(p+1)n}$) :
\begin{align*}
v_1v^{(p)}_{\ap}
 &\overset{(*)}{=}\frac{(pn)!}{(n!)^p}\binom{(p+1)n}{n}
 V_{(p+1)n}(\Delta A,-\Delta A[n-1],
 \ii_0 A[a_0],\ldots,\ii_p A[a_p])\\
 & \overset{({\scriptscriptstyle\bigstar})}{\leq} \frac{((p+1)n)!}{(n!)^{p+1}} \,
 V_{(p+1)n}(A^{p+1},-\Delta A[n-1],
 \ii_0 A[a_0],\ldots,\ii_p A[a_p])\\
 &\overset{(\diamondsuit)}{=}\sum_{j=0}^p w_j
 \overset{(\clubsuit)}{=}n\ma v_0^{p+1}
\end{align*}
where $(*)$ uses the volume-preserving transformation
$ T(x_0,x_1,\ldots,x_p)=(-x_0,x_1-x_0,\ldots,x_p-x_0)$ (and the projection formula), where
$(\diamondsuit)$ uses multilinearity and $(\clubsuit)$ follows from the
assumption $\delta^{(p)}_{\ap}=0$ (see $(\spadesuit)$ above).

Thus to see that equality in $(G^{(p)}_{\ap})$ forces
equality in $v_1\leq nv_0$, it suffices to argue that under this assumption, the monotonicity inequality $(\bigstar)$ in the middle of the above three-line calculation, must be an equality too. To this end, one uses the following lemma,
which follows from the equality case of the
Alexandrov--Fenchel inequality
(see \cite[Theorem 7.4.2]{Sch},
\cite[Proposition 11]{FPS26}, and
\cite[Lemma 2.10]{FKMW26}).

\begin{lemma}\label{lem:propagation}
Let $1\leq m\leq N$, and let
$K,L,C_1,\ldots,C_{N-m}\subseteq\R^N$ be compact convex
sets such that $K\subseteq L$ and, denoting $\mathcal{C}:=(C_1,..., C_{N-m})$, assume that $V_N(K[m],
 \mathcal C) = V_N(L[m],\mathcal{C})>0.$
Then, for every $1\leq s\leq m$ and any compact convex
sets $L_1,\ldots,L_{m-s}\subseteq\R^N$, we have
\begin{align*}
 V_N(K[s],L_1,\ldots,L_{m-s},\mathcal{C})=
 V_N(L[s],L_1,\ldots,L_{m-s},\mathcal{C}).
\end{align*}
\end{lemma}

Recall that, by the proof of the higher-order Godbersen
inequality, our assumption $\delta^{(p)}_{\ap}=0$ implies
\begin{align*}
 V_{(p+1)n}(\Delta A[n],
             \ii_0A[a_0],\ldots,\ii_pA[a_p])=
 V_{(p+1)n}(A^{p+1}[n],
             \ii_0A[a_0],\ldots,\ii_pA[a_p])>0
\end{align*}
(the positivity is due to the assumptions $\dim(A)=n$, $\max a_i \leq n$).
Since $\Delta A\subseteq A^{p+1}$, we can apply 
Lemma~\ref{lem:propagation} with $m=n$, $N-m=pn$, $\mathcal C=(\imath_0 A[a_0], \cdots,\imath_p A[a_p])$ (and $K=\Delta A$, $L=A^{p+1}$): using this Lemma with $s=1$ and
$L_1=\cdots=L_{n-1}=-\Delta A$ yields exactly equality in $(\bigstar)$, finishing the proof.

\section{From equality to stability}\label{sec:stab}
\setlength{\abovedisplayskip}{9pt plus 2pt minus 3pt}
\setlength{\belowdisplayskip}{9pt plus 2pt minus 3pt}

We keep the notations of I), in particular $(\delta_k)_{0\leq k\leq n}$ denote the relative deficit in (classical) Godbersen inequalities $(G_k)$ (note that $\delta_0(A)=\delta_n(A)=0$ for any $A$) ; and $\delta^{(p)}_{a_0,...,a_p}$ denotes the relative deficit in the higher-order Godbersen inequality $(G^{(p)}_{a_0,...,a_p})$. Recall that in both A) and B) the aim was
to prove that $\delta_1=0$. We now want to give an upper bound on
$\delta_1$ in terms of $\delta_k$ in the classical case, and in terms of $\delta^{(p)}_{\ap}$
in the higher-order setting. This would be enough to obtain some stability in Godbersen, since there are stability results for the Minkowski measure of symmetry (see Theorem \ref{thm:boroczky} below, which is a quote from \cite[Theorem~3.2]{Bor96} ; see also \cite[Theorem 2.1]{Sch09}).

By section I), to control $\delta_1$ in terms of $\delta_k$ (or of its higher-order analog), the only missing ingredient is a quantitative version of
Lemma~\ref{lem:propagation}, and in fact we only need to keep the particular case $s=1$ in the conclusion of the latter.

Recall the following inequality of Schneider \cite[Lemma 7.4.1]{Sch}.\par
Put $Q(X,Y)=V_N(X,Y,D_3,\ldots,D_N)$, for fixed compact
convex sets $D_3,\ldots,D_N\subseteq\R^N$. Then, for any compact
convex sets $K,L,M\subseteq\R^N$,
\begin{equation*}
\begin{aligned}
 &\big(Q(K,L)Q(K,M)-Q(K,K)Q(L,M)\big)^2\\
 &\qquad\leq
 \big(Q(K,L)^2-Q(K,K)Q(L,L)\big)
 \big(Q(K,M)^2-Q(K,K)Q(M,M)\big).
\end{aligned}
\tag{Sch}
\end{equation*}

\begin{lemma}\label{lem:quantprop}
Let $1\leq m\leq N$, and let $K,L,C_1,\ldots,C_{N-m}$ be compact
convex sets in $\R^N$. Denote $\mathcal C=(C_1,\ldots,C_{N-m})$.
Assume that $K\subseteq L$ and that, for some $\delta\in[0,1)$,
\[
 V_N(K[m],\mathcal C)\geq(1-\delta)V_N(L[m],\mathcal C)>0.
\]
Then, for any compact convex sets $L_1,\ldots,L_{m-1}\subseteq\R^N$,
\[
 V_N(K,L_1,\ldots,L_{m-1},\mathcal C)
 \geq\big(1-\delta^{1/2^{m-1}}\big)
 V_N(L,L_1,\ldots,L_{m-1},\mathcal C).
\]
\end{lemma}

\begin{proof}
Let us first observe that, for $K\subseteq L$ and $0\leq d<1$,
\[
 Q(K,K)\geq(1-d)Q(K,L)>0
 \quad\Longrightarrow\quad
 Q(K,M)\geq(1-\sqrt d)Q(L,M)
 \tag{$\clubsuit$}
\]
for any compact convex set $M\subseteq\R^N$.
Indeed, by monotonicity,
$Q(K,K)Q(L,L)\geq Q(K,K)Q(K,L)\geq(1-d)Q(K,L)^2$.
Hence, by $(\mathrm{Sch})$ and nonnegativity of mixed volumes,
\[
 \big|Q(K,L)Q(K,M)-Q(K,K)Q(L,M)\big|
 \leq\sqrt d\,Q(K,L)Q(K,M).
\]
It follows that
\[
 Q(K,M)\geq\frac{Q(K,K)}{Q(K,L)}
 \frac{Q(L,M)}{1+\sqrt d}
 \geq\frac{1-d}{1+\sqrt d}Q(L,M)=(1-\sqrt d)Q(L,M).
\]

We now simply iterate $(\clubsuit)$. Fix $L_1,\ldots,L_{m-1}$, which we may
assume to be full-dimensional by continuity of mixed volumes. Thus the assumption $V_N(K[m],\mathcal C)>0$ implies that all mixed volumes until the end of this proof, are positive.
For $0\leq j\leq m-1$, denote
\[
 d_j:=1-\frac{V_N(K[m-j],L_1,\ldots,L_j,\mathcal C)}
 {V_N(K[m-j-1],L,L_1,\ldots,L_j,\mathcal C)}.
\]
By monotonicity, $d_j\in[0,1)$ and
\[ d_0=1-\frac{V_N(K[m],\mathcal C)}{V_N(K[m-1],L,\mathcal C)}
 \leq 1-\frac{V_N(K[m],\mathcal C)}{V_N(L[m],\mathcal C)}
 \leq \delta \]
 (where the last inequality is precisely our assumption).
For $0\leq j\leq m-2$, denote
$Q_j(X,Y)=V_N(X,Y,K[m-j-2],L_1,\ldots,L_j,\mathcal C)$.
Since $Q_j(K,K)=(1-d_j)Q_j(K,L)$, applying $(\clubsuit)$ with
$Q=Q_j$ and $M=L_{j+1}$ gives
\[
 1-d_{j+1}=\frac{Q_j(K,L_{j+1})}{Q_j(L,L_{j+1})}
 \geq1-\sqrt{d_j}.
\]
Thus $d_{j+1}\leq\sqrt{d_j}$, and iterating we obtain
$d_{m-1}\leq d_0^{1/2^{m-1}}\leq\delta^{1/2^{m-1}}$, as desired.
\end{proof}

\noindent\textit{Remark.}
Observe that the only place where we used our assumption on $\delta$, was to bound $d_0$.
Hence the above proof actually gives the slightly stronger estimate:
\begin{equation}
\label{eq:betterlemma2}
 1-\frac{V_N(K,L_1,\ldots,L_{m-1},\mathcal C)}
 {V_N(L,L_1,\ldots,L_{m-1},\mathcal C)}
 \leq\left(1-\frac{V_N(K[m],\mathcal C)}
 {V_N(K[m-1],L,\mathcal C)}\right)^{1/2^{m-1}},
\end{equation}
whenever the denominator on the left hand side is positive.

\medskip
\noindent\textit{Remark 2.}
By reducing to the case of strongly isomorphic polytopes and
using tools from algebraic geometry, one may in fact show that
\eqref{eq:betterlemma2} holds with exponent $1/m$ in place of
$1/2^{m-1}$ (see Theorem~\ref{thm:rel} in \ref{sec:relative}/ with $r=m\geq2$).
One cannot hope for an exponent better than $1/m$ in
Lemma~\ref{lem:quantprop} or in \eqref{eq:betterlemma2}.
Indeed, take $N=m$, $L=\conv\{0,e_1,\ldots,e_m\}$ and, for $0<t<1$,
let $K_t=L\cap\{x_1+\cdots+x_m\geq t\}$.
Taking $L_i=[0,e_i-e_m]$ for $1\leq i\leq m-1$, one obtains
$d_0=t^m$ and $d_{m-1}=t$.

\subsection{A first estimate in the classical case}\label{sec:stA}

Denote $\gamma=1/2^{n-1}$, and let $S_n$ be an $n$-simplex.
We denote by $d_{BM}(A,S_n)$ the Banach-Mazur distance of $A$ to $S_n$, i.e. that infimum of all $\lambda\geq1$
such that $S\subseteq A\subseteq x+\lambda S$ for some $n$-simplex
$S$ and some $x\in\R^n$. The following is the first main result of this note.

\begin{theorem}\label{thm:classstab}
Let $A\subseteq\R^n$ be a convex body, $1\leq k\leq n-1$. Then
\[
 \delta_1\leq \delta_k^\gamma+\frac4n\binom nk\delta_k.
\]
In particular, if $\delta_k\leq(4n^2)^{-1/\gamma}$, then
\[
 d_{BM}(A,S_n)-1
 \leq 2n(n+1)\left(
 \delta_k^\gamma+\frac{2}{k(n-k)}\binom nk\delta_k
 \right).
\]
\end{theorem}

\begin{proof}
 Recall from I/A/ that, by using monotonicity, multilinearity and then summing certain higher Godbersen inequalities, $(G^{(2)}_{a,b,c})$ :
\begin{equation}
\label{eq:rappelIA}
 v_sv_k\leq\sum_{j=0}^s\binom sj v^{(2)}_{n-s,k+s-j,n-k+j}
 \leq\binom ns \binom nk v_0^2.
\end{equation}
Choosing $s=k$ or $s=n-k$ gives in both cases
(omitting terms of weight zero whenever a relative deficit occurs)
\begin{align*}
 (1-\delta_k)^2 \binom nk^2v_0^2&\leq
 \sum_{j=0}^s\binom sj v^{(2)}_{n-s,k+s-j,n-k+j}\\
 &=\binom nk \sum_{j=0}^s \binom sj \binom{n-s}{k-j} (1-\delta^{(2)}_{n-s,k+s-j,n-k+j})v_0^2
 \leq \binom nk^2v_0^2.
\end{align*}
Subtracting and then dividing by $\binom nk^2 v_0^2$, 
we deduce that, for $s=k$ and for $s=n-k$ :
\[
 \sum_{j=0}^{s}  \frac{\binom{s}{j}\binom{n-s}{k-j}}{\binom{n}{k}}
 \delta^{(2)}_{n-s,\,k+s-j,\,n-k+j}
 \le \delta_k(2-\delta_k) \le 2\delta_k.
\]
Since each term on the left is non-negative, we obtain in particular upper bounds of the form $\delta^{(2)}_{n-k,\,2k-j,\,n-k+j} \leq C_{n,k,j} \delta_k$ for all $j\in [|0,k|]$ with $k-j\leq n-k$, and an upper bound of type $\delta^{(2)}_{k,\,n-j,\,n-k+j} \leq C'_{n,k,j} \delta_k$ for all $j\in [|0,n-k|]$ with $j\leq k$. Choosing respectively $j=k-1$ (for $s=k$) and $j=1$ (for $s=n-k$) gives more precisely:
\begin{equation}
\label{eq:bounddeficit2}
\delta^{(2)}_{n-1,k+1,n-k}
\leq\frac{2\binom nk}{k(n-k)}\delta_k \quad ; \quad 
\delta^{(2)}_{n-1,k,n-k+1}
\leq\frac{2\binom nk}{k(n-k)}\delta_k.
\end{equation}
Denote by $w_0=v^{(2)}_{n-1,k+1,n-k}$ and
$w_1=v^{(2)}_{n-1,k,n-k+1}$ the two normalized mixed
volumes associated with these two relative deficits.
The inequality on the right of \eqref{eq:rappelIA}
(with $s=1$), together with \eqref{eq:bounddeficit2}, gives
\begin{equation}
\label{eq:lowboundW}
 0\leq n\binom nk v_0^2-(w_0+w_1)
 \leq\frac{2n}{k(n-k)}\binom nk^2\delta_k v_0^2.
\end{equation}

Let us now take $s=1$ in \eqref{eq:rappelIA}.
To estimate how much we lose by monotonicity, observe that,
with $\mathcal C=(\ii_1A[k],\ii_2A[n-k])$,
\[
 \frac{V_{2n}(\Delta A[n],\mathcal C)}
 {V_{2n}(A^2[n],\mathcal C)}
 =\frac{v_0v_k}{\binom nkv_0^2}=1-\delta_k
\]
by the projection formula and multilinearity (see \cite[Proposition 3.2]{KM26}).
Applying Lemma~\ref{lem:quantprop} with $K=\Delta A$, $L=A^2$,
$m=n$ and $L_1=\cdots=L_{n-1}=-\Delta A$, we get (with $\gamma=\frac{1}{2^{n-1}}$) :
\begin{align*}
 v_1v_k&=\binom{2n}n V_{2n}(\Delta A,-\Delta A[n-1],\mathcal C)\\
 &\geq (1-\delta_k^\gamma)\binom{2n}n
 V_{2n}(A^2,-\Delta A[n-1],\mathcal C)\\
 &=(1-\delta_k^\gamma)(w_0+w_1).
\end{align*}
Putting together the latter lower bound on $v_1v_k$ with the lower bound on $w_0+w_1$ given by \eqref{eq:lowboundW} :
\begin{align*}
 (1-\delta_1)n\binom nk v_0^2
 \geq v_1v_k
 \geq (1-\delta_k^\gamma)(w_0+w_1)
 &\geq (1-\delta_k^\gamma) n \binom nk v_0^2\left( 1-\frac{2\delta_k\binom nk}{k(n-k)} \right)\\
 &\geq n\binom nk v_0^2
 -\frac{2n}{k(n-k)}\binom nk^2\delta_k v_0^2
 -\delta_k^\gamma n\binom nk v_0^2.
\end{align*}
Dividing both ends by $n\binom nk v_0^2$ yields
\[
 \delta_1=1-\frac{v_1}{nv_0} \,
 \leq \,\delta_k^\gamma+\frac{2\binom nk}{k(n-k)}\delta_k \,\leq \,\delta_k^{\gamma} +\frac{4}{n} \binom nk \delta_k,
\]
as wanted.

Finally, recall that $q(A)\geq \frac{v_1}{v_0}=n(1-\delta_1)$.
Hence if $\delta_1<1/n^2$, apply Theorem \ref{thm:boroczky} with $\varepsilon := n\delta_1 <\frac{1}{n}$ to get
\begin{equation}
\label{boroMinkostability}
 d_{BM}(A,S_n)-1\leq\frac{n(n+1)\delta_1}{1-n^2\delta_1}.
 \tag{Bo}
\end{equation}
Under the stated assumption on $\delta_k$, each of the two terms
in our bound on $\delta_1$ is at most $1/(4n^2)$, since
$\binom nk\leq 2^n$ and $2^{n-1}\geq n$.
Thus $1-n^2\delta_1\geq1/2$. This finishes the proof.
\end{proof}
For the reader's convenience, let us quote here the stability result of B\"or\"oczky and Schneider for the Minkowski measure of asymmetry, which we just used.  Let $S_n$ denote an arbitrary $n$-simplex.

\begin{theorem}[{\cite[Theorem~3.2]{Bor96},
                 \cite[Theorem~2.1]{Sch09}}]
\label{thm:boroczky}
Let $A\subseteq\R^n$ be a convex body such that
$q(A)\geq n-\epsilon$, with $0\leq\epsilon<1/n$. Then
\[
 d_{BM}(A,S_n)-1
 \leq\frac{(n+1)\epsilon}{1-n\epsilon}.
\]
\end{theorem}

\subsection{A first estimate in the higher-order case}\label{sec:stB}

As in I/B/, fix $p\geq1$ and integers $a_0,\ldots,a_p$
such that $1\leq a_i\leq n-1$ for all $i$ and
$a_0+\cdots+a_p=pn$.
Recall that $\gamma=1/2^{n-1}$ and that $\ca=\ma$.

\begin{theorem}\label{thm:higherstab}
Let $A\subseteq\R^n$ be a convex body and denote
$\delta=\delta^{(p)}_{\ap}$. Then
\[
 \delta_1\leq\delta^\gamma+
 \frac{2(p+1)}n\ca\delta.
\]
In particular, if $\delta\leq(4n^2)^{-1/\gamma}$, then
\[
 d_{BM}(A,S_n)-1
 \leq 2n(n+1)\left(
 \delta^\gamma+\frac{2(p+1)}n\ca\delta
 \right).
\]
\end{theorem}

Observe that, when $p=1$ and $(a_0,a_1)=(k,n-k)$,
the first assertion of Theorem~\ref{thm:higherstab}
coincides with that of Theorem~\ref{thm:classstab}.

\begin{proof}
As in I/B/, we first pass to $\R^{2pn}$ and use the inclusion
\[
 -\Delta_{p,0}A\subseteq
 -\Delta_{2p}A+\jj_1A+\cdots+\jj_pA.
\]
Denote $d_i=n-a_i$, so that $d_0+\cdots+d_p=n$ and
$\ca=\binom n{d_0,\ldots,d_p}$.

Recall from I/B/ that, by using monotonicity,
multilinearity and then summing certain higher-order
Godbersen inequalities of order $2p$, we get, picking
$(\bp)$ to be any permutation of $(\ap)$,
\begin{align*}
 (1-\delta)^2\ca^2v_0^{2p}
 &=v^{(p)}_{\ap}v^{(p)}_{\bp}\\
 &\leq\sumc
 \binom{b_0}{c_0,\ldots,c_p}\vac\\
 &\leq\ca\sumc
 \binom{b_0}{c_0,\ldots,c_p}
 \binom{n-b_0}{d_0-c_0,\ldots,d_p-c_p}v_0^{2p}\\
 &=\ca^2v_0^{2p}.
\end{align*}
Here we used that
\[
 \binom n{b_0}\binom{b_0}{n-b_1,\ldots,n-b_p}
 =\ca.
\]

Subtracting and then dividing by $\ca^2v_0^{2p}$,
we deduce that
\begin{align*}
 \sumc
 \frac{\binom{b_0}{c_0,\ldots,c_p}
 \binom{n-b_0}{d_0-c_0,\ldots,d_p-c_p}}
 {\ca}
 \, \delta^{(2p)}_{a_0+c_0,\ldots,a_p+c_p,b_1,\ldots,b_p}
\leq\delta(2-\delta)\leq2\delta,
\end{align*}
where the sum is restricted to tuples satisfying
$0\leq c_i\leq d_i$ for all $i$.

Since each term on the left hand side is nonnegative,
we obtain, in particular, upper bounds on each of the
relative deficits appearing in the sum.

Let us now make exactly the same choices as in I/B/.
Picking $(\bp)=(\ap)$, $c_0=1$, $c_1=d_1-1$ and
$c_j=d_j$ for $2\leq j\leq p$ gives
\[
 \frac{\binom{a_0}{1,d_1-1,d_2,\ldots,d_p}d_0}
 {\ca}
 \delta^{(p+1)}_{n-1,a_0+1,a_1,\ldots,a_p}
 \leq2\delta.
\]
Indeed, $a_j+c_j=n$ for $2\leq j\leq p$, so that,
by the projection formula, we are left with a Godbersen
inequality of order $p+1$, with the same relative deficit.

Since $\binom{a_0}{1,d_1-1,d_2,\ldots,d_p}\geq1$,
we obtain
\[
 \delta^{(p+1)}_{n-1,a_0+1,a_1,\ldots,a_p}
 \leq\frac{2\ca}{d_0}\delta.
\]

Similarly, for $1\leq\ell\leq p$, interchanging $a_0$
and $a_\ell$ in $(\bp)$ only, and picking $c_\ell=1$,
$c_0=d_0-1$ and $c_j=d_j$ for $j\neq0,\ell$, gives
\[
 \delta^{(p+1)}_{n-1,a_0,\ldots,a_{\ell-1},
 a_\ell+1,a_{\ell+1},\ldots,a_p}
 \leq\frac{2\ca}{d_\ell}\delta.
\]
Indeed, observe that the $c_j$ sum to
$n-d_\ell=a_\ell=b_0$, and that this time
\[
 \binom{n-b_0}{d_0-c_0,\ldots,d_p-c_p}
 =\binom{d_\ell}{1,d_\ell-1}=d_\ell.
\]

Recall from I/B/ the notation
\[
 w_\ell=v^{(p+1)}_{n-1,a_0,\ldots,a_{\ell-1},
 a_\ell+1,a_{\ell+1},\ldots,a_p},
 \qquad 0\leq\ell\leq p,
\]
for the $p+1$ normalized mixed volumes associated
with these $p+1$ relative deficits.
Since the right hand side of the corresponding
Godbersen inequality is $d_\ell\ca v_0^{p+1}$,
we obtain, for all $0\leq\ell\leq p$,
\[
 0\leq d_\ell\ca v_0^{p+1}-w_\ell
 \leq 2\ca^2\delta v_0^{p+1}.
\]
Summing these $p+1$ inequalities gives the quantitative
version of $(\spadesuit)$ in I/B/,
\begin{equation}
\label{eq:quantspadesuit}
 0\leq n\ca v_0^{p+1}-\sum_{\ell=0}^p w_\ell
 \leq 2(p+1)\ca^2\delta v_0^{p+1}.
\end{equation}

It remains to estimate how much we lose by monotonicity
in $({\scriptscriptstyle\bigstar})$ of I/B/.
Let us now pass to $\R^{(p+1)n}$ and denote
$\Delta=\Delta_{p+1}$ and
$\mathcal C=(\ii_0A[a_0],\ldots,\ii_pA[a_p])$.
Observe that
\[
 \frac{V_{(p+1)n}(\Delta A[n],\mathcal C)}
 {V_{(p+1)n}(A^{p+1}[n],\mathcal C)}
 =\frac{v_0v^{(p)}_{\ap}}{\ca v_0^{p+1}}
 =1-\delta
\]
by the projection formula and multilinearity.
Indeed, when expanding the denominator using
$A^{p+1}=\ii_0A+\cdots+\ii_pA$, the only terms
which do not vanish are those in which we pick
$\ii_jA$ exactly $n-a_j$ times for each $j$.

Applying Lemma~\ref{lem:quantprop} with $K=\Delta A$,
$L=A^{p+1}$, $m=n$ and
$L_1=\cdots=L_{n-1}=-\Delta A$, we get
\begin{align*}
 v_1v^{(p)}_{\ap}
 &=\frac{((p+1)n)!}{(n!)^{p+1}}
 V_{(p+1)n}(\Delta A,-\Delta A[n-1],\mathcal C)\\
 &\geq(1-\delta^\gamma)
 \frac{((p+1)n)!}{(n!)^{p+1}}
 V_{(p+1)n}(A^{p+1},-\Delta A[n-1],\mathcal C)\\
 &=(1-\delta^\gamma)\sum_{\ell=0}^p w_\ell.
\end{align*}

Putting together the latter lower bound on
$v_1v^{(p)}_{\ap}$ with the lower bound on
$\sum_{\ell=0}^p w_\ell$ given by
\eqref{eq:quantspadesuit}, we find
\begin{align*}
 (1-\delta_1)n\ca v_0^{p+1}
 \geq v_1v^{(p)}_{\ap}
 &\geq(1-\delta^\gamma)\sum_{\ell=0}^p w_\ell\\
 &\geq(1-\delta^\gamma)n\ca v_0^{p+1}
 \left(1-\frac{2(p+1)}n\ca\delta\right)\\
 &\geq n\ca v_0^{p+1}
 -2(p+1)\ca^2\delta v_0^{p+1}
 -\delta^\gamma n\ca v_0^{p+1}.
\end{align*}
Dividing both ends by $n\ca v_0^{p+1}$ yields
\[
 \delta_1=1-\frac{v_1}{nv_0}
 \leq\delta^\gamma+\frac{2(p+1)}n\ca\delta,
\]
as wanted.

Finally, assume that $\delta\leq(4n^2)^{-1/\gamma}$.
Since the $d_i$ are positive integers summing to $n$,
we have $p+1\leq n$ and $\ca\leq n!$. Hence
\[
 \frac{2(p+1)}n\ca\delta
 \leq 2n!(4n^2)^{-2^{n-1}}
 \leq\frac1{4n^2},
\]
where the last inequality follows from $n!\leq n^n$
and $2^{n-1}\geq n$.
Thus $\delta_1\leq1/(2n^2)$ and we conclude as in II/A/,
using \eqref{boroMinkostability}.
\end{proof}

\normalsize
\section{Minkowski asymmetry and distance to a simplex}\label{sec:end}

At the end of II/A/ we used \eqref{boroMinkostability} to pass from
an upper bound on $\delta_1$ to an upper bound on $d_{BM}(A,S_n)-1$.
This required that $\delta_1<1/n^2$. We first show how to get an estimate, without this restrictive assumption on $\delta_1$.

Recall that, for a non-singleton compact convex set $M\subseteq\R^n$,
\[
  q(M)=\min\{\lambda\ge1:\ -M\subseteq z+\lambda M
               \text{ for some }z\in\R^n\}.
\]
In particular, $n-q(A)\leq n\delta_1$.
B\"or\"oczky \cite[Section~8, (38)--(39)]{Bor} used this
comparison to bound $\bm(A,S_n)-1$ by $8n^3\delta_1$.

\begin{proposition}[Global stability in terms of Minkowski asymmetry]\label{lem:endglobal}
Let $A\subseteq\R^n$ be a convex body. Then
\begin{equation}\label{eq:endpoint-global}
 \bm(A,S_n)-1\leq \frac{45}{16}\bigl(n-q(A)\bigr)
 \leq\frac{45}{16}\,n\delta_1.
\end{equation}
\end{proposition}

To see where the difficulty lies, consider the contact points of
$A$ with a translate of $-q(A)A$ containing $A$.
These points may be affinely dependent. We shall allow all points of $A$
as vertices of an inscribed simplex, but give a greater weight to
certain contact points when maximizing its volume. The paragraph C below gives a proof of Proposition 1, relying on A/, B/.

\subsection{Contact directions}\label{sec:contacts}
For a compact convex set $M$ put
$h_M(u)=\max_{x\in M}\langle x,u\rangle$ and
$w(M,u)=h_M(u)+h_M(-u)$ for every $u\in\R^n$.
For an $n$-simplex with ordered vertices $p_0,\ldots,p_n$, its vertex
coordinates (barycentric coordinates) are the unique affine functions
$\lambda_i:\R^n\to\R$ satisfying
\[
 x=\sum_{i=0}^n\lambda_i(x)p_i,\qquad
 \sum_{i=0}^n\lambda_i(x)=1.
\]
They identify the simplex with the set of nonnegative vectors of
coordinate sum one. We give the contact argument in the affine hull
of $M$, which may have dimension less than $n$. We normalize the contact directions as in the
proof of \cite[Theorem~2]{BY}.

\begin{lemma}[Contact directions]\label{lem:contacts}
For a non-singleton compact convex set $M\subset\R^n$, after translation
one has $-M\subseteq sM$ for $s=q(M)$, and there are vectors
$u_0,\ldots,u_m$ spanning an $m$-dimensional subspace such that
\begin{equation}\label{eq:contacts}
 \sum_i u_i=0,\quad\sum_i h_M(u_i)=1,\quad
 h_M(-u_i)=s h_M(u_i),\quad 1\le s\le m\le\dim M .
\end{equation}
If $s>n-1$, the functions $x\mapsto h_M(u_i)-\langle x,u_i\rangle$
are the vertex coordinates of a simplex containing $M$.
\end{lemma}
\begin{proof}
Work in the affine hull of $M$, translated to a linear space $E$, and let $s$ be
the least positive factor for which $-M\subseteq z+sM$ with $z\in E$.
Large dilates centered at a relative interior point give admissible
factors. Comparison of diameters gives $s\ge1$, and the minimum
exists by compactness since translations are bounded for bounded factors.
Translating $M$ by $z/(1+s)$ gives $-M\subseteq sM$. Then $0$ lies
in the relative interior of $M$, since for every unit vector $u\in E$
we have $0<h_M(u)+h_M(-u)\le(1+s)h_M(u)$.

A unit vector $u\in E$ is active if $h_M(-u)=s h_M(u)$.
The convex hull of the active directions contains zero
\cite[Lemma~16]{BY}. Indeed, there is at least one such direction
by compactness and minimality of $s$. If the asserted inclusion failed, strict separation would give
$v\in E$ with $\langle v,u\rangle>0$ on the compact set of active
directions. For small $t>0$ the function
$s h_M(u)-h_M(-u)+t\langle v,u\rangle$ would then be strictly positive
on the entire sphere, by positivity of the last term on a neighborhood
of that set and a positive minimum of the original difference on
its complement. We could consequently decrease $s$ in the inclusion
$-M\subseteq tv+sM$, a contradiction.

Choose a minimal family of active directions whose convex hull
contains $0$. They are affinely independent, since otherwise one
could vary the positive coefficients representing $0$ along an
affine dependence until a coefficient vanishes. Multiply the
directions by these coefficients and rescale them all by a common
positive factor to obtain $u_0,\ldots,u_m$ satisfying
\[
 \sum_i u_i=0,\qquad \sum_i h_M(u_i)=1,\qquad
 h_M(-u_i)=s h_M(u_i),\qquad m\le\dim E .
\]
The affine functions $x\mapsto h_M(u_i)-\langle x,u_i\rangle$
are nonnegative on $M$ and sum to one. Their maxima on $M$ are
$(1+s)h_M(u_i)$ and thus at most one. Summing gives
$s\le m\le\dim E$. The selected directions span a space of dimension
$m$ by their affine independence before rescaling and the fact
that their affine hull contains zero. If $s>n-1$ then $m=n$.
The linear part of
\[
 x\longmapsto \big(h_M(u_i)-\langle x,u_i\rangle\big)_{i=0}^n
\]
has rank $n$, because a vector orthogonal to all the $u_i$ must
vanish. Its image is contained in the $n$-dimensional subspace of
coordinate sum zero and therefore equals it. The displayed map
is an affine bijection onto the hyperplane of coordinate sum one.
Taking the preimage of the standard simplex there proves the claim.
\end{proof}

\subsection{Moving the facets of an inscribed simplex}\label{sec:facets}

Fix an $n$-simplex $T=\conv\{p_0,\ldots,p_n\}\subseteq A$.
For each $0\le i\le n$ let $\nu_i$ be the outer normal to the facet opposite
$p_i$, scaled so that $w(T,\nu_i)=h_T(\nu_i)+h_T(-\nu_i)=1$.
This normalization measures distances perpendicular to the facet
in units of the corresponding altitude. The vertex coordinates are the
affine functions $\lambda_i(x)=h_T(\nu_i)-\langle x,\nu_i\rangle$, since
\[
 \lambda_i(p_j)=h_T(\nu_i)-\langle p_j,\nu_i\rangle
 =\begin{cases}1,&j=i,\\0,&j\ne i.\end{cases}
\]
As $\sum_i\lambda_i(x)=1$ for every $x\in\R^n$, comparison of the
linear and constant terms gives
\[
 \sum_{i=0}^n\nu_i=0,\qquad \sum_{i=0}^n h_T(\nu_i)=1 .
\]

\begin{lemma}[Outer dilation of a fixed simplex]\label{lem:outer-dilation}
Let $A\subset\R^n$ be a convex body containing the $n$-simplex $T$
with vertex coordinates $\lambda_i$ and normalized facet normals
$\nu_i$ as above.
Put
\[
 \alpha_i=-\min_A\lambda_i,\qquad
 z_*=-\sum_{i=0}^n\alpha_i p_i,\qquad
 \lambda_*=1+\sum_{i=0}^n\alpha_i .
\]
Then
\[
 A\subseteq\bigcap_{i=0}^n\{x:\langle x,\nu_i\rangle\le h_A(\nu_i)\}
 =z_*+\lambda_*T .
\]
Every translate of a positive dilate of $T$ containing $A$ contains
$z_*+\lambda_*T$. The least dilation factor is
\[
 \lambda_*=\sum_{i=0}^n h_A(\nu_i)
           =\frac{V_n(A,T[n-1])}{|T|},
\]
and $z_*$ is the unique translation vector attaining it.
\end{lemma}

\begin{proof}
We have $\alpha_i=h_A(\nu_i)-h_T(\nu_i)\ge0$ since $T\subseteq A$.
The support values of the proposed translate in all facet directions
agree with those of $A$, since
\[
\begin{aligned}
 h_{z_*+\lambda_* T}(\nu_i)
 &=h_T(\nu_i)+\sum_j\alpha_j
      \bigl(h_T(\nu_i)-\langle p_j,\nu_i\rangle\bigr)\\
 &=h_T(\nu_i)+\alpha_i=h_A(\nu_i).
\end{aligned}
\]
A positive dilate of $T$ and each of its translates are intersections
of their supporting halfspaces with these same facet normals. This
proves the intersection formula. If $A\subseteq z+\lambda T$ with
$\lambda>0$, then
\[
 \langle z,\nu_i\rangle+\lambda h_T(\nu_i)\ge h_A(\nu_i)
 \qquad(0\le i\le n).
\]
Thus $z+\lambda T$ contains the displayed intersection. Summing gives
$\lambda\ge\sum_i h_A(\nu_i)=\lambda_*$. Equality forces equality in
each direction, so $\langle z-z_*,\nu_i\rangle=0$ for every $i$.
The normals span $\R^n$, since otherwise the intersection of the facet
halfspaces of $T$ would contain a line. Hence $z=z_*$.

Finally, let $F_i$ be the facet opposite $p_i$. Its altitude is
$1/\|\nu_i\|$, so $|F_i|_{n-1}=n|T|_n\|\nu_i\|$.
The facet formula for mixed volumes \cite[Section~5.1]{Sch} gives
\[
 V_n(A,T[n-1])
 =\frac1n\sum_i |F_i|_{n-1}\,
           h_A\!\left(\frac{\nu_i}{\|\nu_i\|}\right)
 =|T|_n\sum_i h_A(\nu_i).
 \qedhere
\]
\end{proof}

For completeness, the minimum below is attained. Along a minimizing
sequence the vertices belong to $A$, the translations are bounded
and the volumes of the simplices are bounded away from zero, since
$A\subseteq z+\lambda T$ implies $|T|\geq\lambda^{-n}|A|$.
Passing to a subsequence and using Lemma~\ref{lem:outer-dilation} gives
\[
 \bm(A,S_n)=
 \min_{\substack{T\subseteq A\\T\text{ an }n\text{-simplex}}}
 \frac{V_n(A,T[n-1])}{|T|}.
\]

\subsection{A weighted choice of the vertices}\label{sec:weighted}

\begin{proof}[Proof of Proposition~\ref{lem:endglobal}]
Apply Lemma~\ref{lem:contacts} with $M=A$ and $s=q(A)$.
We use the translation and the three identities in \eqref{eq:contacts}
for every value of $q(A)$. If $m<n$, append
$u_{m+1}=\cdots=u_n=0$. Since $h_A(0)=0$, this preserves all three
identities and gives $n+1$ indices, one for each vertex to be chosen.
Thus $-A\subseteq q(A)A$ and
\begin{equation}\label{eq:contact-normalization}
 \sum_{i=0}^n u_i=0,\qquad
 \sum_{i=0}^n h_A(u_i)=1,\qquad h_A(-u_i)=q(A)h_A(u_i).
\end{equation}
Choose $x_i\in A$ with $\langle x_i,u_i\rangle=-h_A(-u_i)$.
For $u_i\ne0$, the last identity in \eqref{eq:contact-normalization}
shows that $x_i$ is a contact point of $A$ and $-q(A)A$ with
outer normal $-u_i$.
For $u_i=0$ we may repeat any chosen point. By
\eqref{eq:contact-normalization}, for each $x\in A$,
\begin{equation}\label{eq:contact-slacks}
 h_A(u_j)-\langle x,u_j\rangle\ge0,\qquad
 \sum_{j=0}^n\bigl(h_A(u_j)-\langle x,u_j\rangle\bigr)=1 .
\end{equation}
At $x=x_i$ the $i$th summand is the width $w(A,u_i)$.
Thus $\eta_i=1-w(A,u_i)$ is nonnegative, being the sum of the
other terms in \eqref{eq:contact-slacks}. Moreover,
\eqref{eq:contact-normalization} gives
\begin{equation}\label{eq:contact-gaps}
 1-\eta_i=(1+q(A))h_A(u_i),\qquad
 \sum_{i=0}^n \eta_i=n+1-(1+q(A))=n-q(A).
\end{equation}

\medskip\noindent\emph{Selecting an inscribed simplex.}
The maximum of the $i$th affine function in \eqref{eq:contact-slacks}
on $A$ is $1-\eta_i$. We take $q_i$ to be a nondecreasing function of
this maximum. More precisely, a pair $(x,t)\in\R^n\times(0,\infty)$ is
admissible if it belongs to the compact set
\[
 (A\times\{1\})\cup\{(x_i,q_i):0\le i\le n\},\qquad
 q_i=\frac{9}{\max\{5,4+5\eta_i\}} .
\]
The weights $q_i$ will make the upper bounds obtained in the two
cases of \eqref{eq:facet-cost} equal.
Since $0\le \eta_i\le1$, we have $1\le q_i\le9/5$.

Choose $n+1$ admissible pairs $(p_j,\omega_j)$ maximizing
\[
 |\conv\{p_0,\ldots,p_n\}|\prod_{j=0}^n \omega_j .
\]
A maximum exists by compactness. It is positive even if all the
weights are required to be one. Hence the points $p_0,\ldots,p_n$
are the vertices of an $n$-simplex $T\subseteq A$.
For each chosen pair with weight greater than one, take any index
$i$ for which the pair is $(x_i,q_i)$. The chosen points $p_j$ are
distinct, so these indices are distinct even if some of the original
$x_i$ coincide. Assign the unused indices to the remaining pairs.
After this relabelling,
\begin{equation}\label{eq:weighted-index}
 \omega_i>1\quad\Longrightarrow\quad (p_i,\omega_i)=(x_i,q_i).
\end{equation}

\medskip\noindent\emph{Replacing one vertex.}
Fix $0\le j\le n$. Let $\lambda_j(x)=h_T(\nu_j)-\langle x,\nu_j\rangle$
be the vertex coordinate of $T$ at $p_j$. Replace the pair $(p_j,\omega_j)$ by any admissible
pair $(x,t)$. This fixes the base opposite $p_j$ and multiplies
the height by $|\lambda_j(x)|$, also when the new height is zero.
Thus the ratio of weighted volumes is $t|\lambda_j(x)|/\omega_j$.
By maximality,
\begin{equation}\label{eq:height-bounds}
 t|\lambda_j(x)|\le \omega_j\qquad(0\le j\le n).
\end{equation}
Choosing $(x,1)$ in \eqref{eq:height-bounds} gives
$|\lambda_i(x)|\le \omega_i$ for every $x\in A$. We now apply
Lemma~\ref{lem:outer-dilation} to the maximizing simplex $T$.
The least dilation factor for this particular $T$ is
$1+\sum_i\alpha_i$. The minimum over all inscribed simplices is
at most this value. Hence
\begin{equation}\label{eq:least-dilation}
 \bm(A,S_n)-1\le\sum_i\alpha_i,\qquad
 0\le\alpha_i=-\min_A\lambda_i\le \omega_i .
\end{equation}

\medskip\noindent\emph{Comparing the two families of affine functions.}
To relate the numbers $\alpha_i$ to the $\eta_i$ in
\eqref{eq:contact-gaps}, express the functions in
\eqref{eq:contact-slacks} in the vertex coordinates of $T$. For
$0\le i,j\le n$ put
\[
 b_{ij}=h_A(u_i)-\langle p_j,u_i\rangle,\qquad
 s_i=\sum_{j=0}^n b_{ij}\omega_j .
\]
By \eqref{eq:contact-slacks} the $b_{ij}$ are nonnegative and each
column sums to one, so $\sum_i s_i=\sum_i \omega_i$. Since the left side
below is affine, for every $x\in\R^n$ we have
\[
 h_A(u_i)-\langle x,u_i\rangle=\sum_{j=0}^n b_{ij}\lambda_j(x).
\]
At $x_i$ the left side equals $1-\eta_i$. Applying
\eqref{eq:height-bounds} with $(x_i,q_i)$ yields
\[
 q_i(1-\eta_i)\le\sum_j b_{ij}\omega_j=s_i .
\]
If $\omega_i>1$, then $b_{ii}=1-\eta_i$ by \eqref{eq:weighted-index}.
Evaluate the same identity at a point of $A$ where
$\lambda_i=-\alpha_i$ and use \eqref{eq:height-bounds} with
weight one to bound $\lambda_j\le \omega_j$ for $j\ne i$.
This gives
\[
 0\le -\alpha_i(1-\eta_i)+\sum_{j\ne i} b_{ij}\omega_j
   =s_i-(q_i+\alpha_i)(1-\eta_i).
\]

\medskip\noindent\emph{Summing the estimates.}
Since $\sum_i(s_i-\omega_i)=0$, the sum of $4\alpha_i-5(s_i-\omega_i)$
over $i$ equals $4\sum_i\alpha_i$. The coefficients $4$ and $5$ are
chosen so that the last inequality reduces to a square. For $\omega_i=1$ the first
bound on $s_i$ and $\alpha_i\le1$ give
\[
 4\alpha_i-5(s_i-\omega_i)\le 9-5q_i(1-\eta_i).
\]
For $\omega_i>1$ use the second bound and $\alpha_i\le q_i$ to get
\[
 4\alpha_i-5(s_i-\omega_i)
 \le 5q_i \eta_i+(5\eta_i-1)\alpha_i
 \le q_i\big(5\eta_i+\max\{0,5\eta_i-1\}\big).
\]
These two upper bounds coincide since
$q_i(5+\max\{0,5\eta_i-1\})=9$. Explicitly,
\begin{equation}\label{eq:facet-cost}
 4\alpha_i-5(s_i-\omega_i)\le
 \begin{cases}
 9\eta_i,&\eta_i\le1/5,\\[2pt]
 \displaystyle\frac{9(10\eta_i-1)}{4+5\eta_i},&\eta_i>1/5
 \end{cases}
 \quad\le\frac{45}{4}\eta_i.
\end{equation}
Indeed, for the second case
$5\eta_i(4+5\eta_i)-4(10\eta_i-1)=(5\eta_i-2)^2\ge0$.
Summing and using \eqref{eq:least-dilation} and \eqref{eq:contact-gaps}
gives
\[
 \bm(A,S_n)-1\le\sum_i\alpha_i
 \le\frac{45}{16}\sum_i \eta_i=\frac{45}{16}\bigl(n-q(A)\bigr).
\]
Finally $-A\subseteq q(A)A$ and monotonicity imply
\[
 n(1-\delta_1(A))|A|=V_n(A[n-1],-A)
 \le q(A)|A|.
\]
This proves the second inequality in \eqref{eq:endpoint-global}.
\end{proof}

Combining Proposition~\ref{lem:endglobal} with
Theorem~\ref{thm:higherstab} already gives, for every value of
$\delta=\delta^{(p)}_{\ap}$,
\[
 d_{BM}(A,S_n)-1\leq\frac{45}{16}\,n
 \left(\delta^\gamma+\frac{2(p+1)}n\ca\delta\right).
\]
We now return to the comparison of $\delta_1$ with $\delta$.

\section{Global stability with the optimal exponent}\label{sec:optimal}
\subsection{The global bounds}\label{sec:statement}

Recall that in II/B/ we obtained the same exponent
$\gamma=1/2^{n-1}$ for every choice of $a_0,\ldots,a_p$.
We shall see that the optimal exponent is determined by the
\emph{smallest} of these multiplicities.

\begin{theorem}\label{thm:main}
Let $A\subseteq\R^n$ be a convex body. Let $p\geq1$ and let
$1\leq a_0,\ldots,a_p\leq n$ be integers summing to $pn$.
Denote $r=\min_{0\leq i\leq p}a_i$ and
$\delta=\delta^{(p)}_{\ap}(A)$. Then
\begin{align}
 \delta_1(A)&\le
 \begin{cases}
 \delta^{1/r},&r=1,2,\\
 5\delta^{1/r},&r\ge3,
 \end{cases}\label{eq:first}\\
 \bm(A,S_n)-1&\le
 \begin{cases}
 (45/16)n\delta^{1/r},&r=1,2,\\
 (225/16)n\delta^{1/r},&r\ge3.
 \end{cases}\label{eq:global}
\end{align}
For each fixed list $(\ap)$ the exponent $1/r$ is optimal
in both inequalities. The linear dependence on $n$ in
\eqref{eq:global} is also optimal.
\end{theorem}

In particular, taking $p=1$ and $(a_0,a_1)=(k,n-k)$ with
$1\leq k\leq n/2$, we obtain
\[
 d_{BM}(A,S_n)-1\leq
 \begin{cases}
 (45/16)n\delta_k^{1/k},& k=1,2,\\
 (225/16)n\delta_k^{1/k},& k\geq3.
 \end{cases}
\]
For $k>n/2$ use $\delta_k=\delta_{n-k}$. Taking $\delta=0$
recovers the characterization of equality recalled in I/.

By Proposition~\ref{lem:endglobal}, it suffices to prove
\eqref{eq:first} and the assertions on optimality.
Let us first explain why improving Lemma~\ref{lem:quantprop}
alone would not give the desired exponent. In II/B/ we used
\[
 \Delta_{p+1}A\subseteq A^{p+1}
\]
with $n$ variable arguments. Even with the exponent $1/m$ of
Remark~2 in II/, this gives $1/n$. Instead we shall apply
the strengthened lemma to the \emph{first} inclusion of I/B/,
\eqref{eq:first-inclusion}, with just $r$ variable arguments.
We shall also allow the second list of multiplicities to vary.
The first change gives the exponent $1/r$. The second will allow us
to bound the coefficient in \eqref{eq:first} independently of $n$.

\subsection{Relative first variation}\label{sec:relative}
For $N\geq1$, denote by $\mathcal K^N$ the class of nonempty
compact convex subsets of $\R^N$, of any dimension.
We prove the following result in Appendix~\ref{sec:lattice}
by counting lattice points and dividing Laurent polynomials.

\begin{theorem}[Relative first variation]\label{thm:rel}
Let $2\le r\le N$ and let $W$ be a positive multiple of
$V_N(\,\cdot\,,\ldots,\,\cdot\,,C_1,\ldots,C_{N-r})$, with $r$
variable arguments and fixed $C_i\in\mathcal K^N$.
Let $K\subseteq L$ be nonempty compact convex sets in $\R^N$
with $W(L,K[r-1])>0$. For any list
$\mathcal L=(L_1,\ldots,L_{r-1})$ in $\mathcal K^N$,
\begin{equation}\label{eq:rel}
 W(L,\mathcal L)-W(K,\mathcal L)
 \le\left(1-\frac{W(K[r])}{W(L,K[r-1])}\right)^{1/r}
 W(L,\mathcal L).
\end{equation}
\end{theorem}

To see the role of the first variation, multilinearity gives
\[
 \frac1r\left.\frac{\mathrm d}{\mathrm dt}\right|_{t=0^+}
 W\big(((1-t)K+tL)[r]\big)
 =W(L,K[r-1])-W(K[r]).
\]
Dividing this difference by $W(L,K[r-1])$ gives the quantity
under the root in \eqref{eq:rel}. In our application we know the
values with all $r$ arguments equal to $K$ or all equal to $L$.
Since $W(L,K[r-1])\le W(L[r])$, increasing the denominator in
the fraction in \eqref{eq:rel} gives the weaker estimate
\begin{equation}\label{eq:relweak}
 W(K,\mathcal L)\ge
 \left[1-\left(1-\frac{W(K[r])}{W(L[r])}\right)^{1/r}\right]
 W(L,\mathcal L),
\end{equation}
which suffices here. The sets $L_i$ may extend outside the affine
hull of $K$, as the coordinate copies in Lemma~\ref{lem:axiseval}
do for $p>1$. The proof of Corollary~\ref{lem:prod} on
p.~\pageref{lem:prod} gives the substitution in \eqref{eq:relweak}
and verifies the positivity hypothesis.

\paragraph{Relation to Remark~2 in II/.}
For $r=m$, dividing \eqref{eq:rel} by $W(L,\mathcal L)>0$
gives precisely \eqref{eq:betterlemma2} with exponent $1/m$.
For $m=1$ the assertion is immediate.
When $W(K[r])=W(L[r])>0$, \eqref{eq:relweak} and monotonicity
give equality for every choice of the $r-1$ tests.
This also recovers the case of arbitrary $s$ in
Lemma~\ref{lem:propagation}. Indeed, keep $r-s$ tests fixed and
take the other $s-1$ to be $j$ copies of $L$ and $s-1-j$ copies
of $K$, successively for $j=0,\ldots,s-1$.

\paragraph{Optimality of the exponent in the lemma.}
To check the example in Remark~2, let $m\geq2$. The removed
simplex has volume $t^m|L|$, and
$V_m(K_t[m-1],L)=|L|$ by the facet formula. Indeed, the only
facet normal of $K_t$ at which $h_L$ is nonzero is the outer
normal of the facet opposite the origin in $L$, and this facet
is unchanged. Hence $d_0=t^m$. The segments $L_i$ span the
hyperplane orthogonal to $(1,\ldots,1)$. By the projection
formula the last quotient in the iteration is the ratio of
the lengths of the projections of $K_t$ and $L$ onto the line
spanned by this vector. Thus $1-d_{m-1}=1-t$. This also shows
that the constant one in front of $d_0^{1/m}$ is optimal.

\subsection{Two lists of multiplicities}\label{sec:prod}
We use the notation of I/B/ and II/B/. Write
$\mathbf a=(\ap)$ and $d_i=n-a_i$. We call each group of repeated arguments
corresponding to a single embedding a \emph{slot}.

\paragraph{Interpretation of the mixed volume.}
By the volume polynomial, the coefficient of $\prod_{i=0}^p t_i^{a_i}$ in
\[
 \vol_{pn}\bigl(-t_0\Delta_p A+
          (t_1A\times\cdots\times t_pA)\bigr)
\]
is $(n!)^p v^{(p)}_{\ap}/\prod_i a_i!$.
The reflection of this Minkowski sum in the origin consists of the translation vectors
$(x_1,\ldots,x_p)$ for which $t_0A$ and the sets $x_i+t_i A$,
$1\le i\le p$, have a common point. Indeed, such a vector has
$x_i=y-y_i$ with $y\in t_0A$ and $y_i\in t_iA$. This is the
translative interpretation in Schneider \cite[pp.~532--533,
(17)--(18)]{SchMix}. 

\paragraph{Permutation and deletion of slots.}
Allow the bodies in the different slots to vary and put
\begin{equation}\label{eq:Ggeneral}
 v^{(p)}_{\ap}(A_0,\ldots,A_p)
 =\frac{(pn)!}{(n!)^p}V_{pn}
 \bigl(-\Delta_p A_0[a_0],\ii_1A_1[a_1],\ldots,\ii_pA_p[a_p]\bigr).
\end{equation}
Permuting the pairs $(A_i,a_i)$ preserves \eqref{eq:Ggeneral}.
Indeed, writing $e_1,\ldots,e_p$ for the standard basis of $\R^p$ and
$e_0=-\sum_{i=1}^p e_i$, any $p$ of these $p+1$ vectors form a lattice
basis. The sum of all $p+1$ vectors is zero, so a permutation of $e_0,\ldots,e_p$ extends
to an invertible linear map $U:\R^p\to\R^p$ with $|\det U|=1$.
Applying its matrix to the $p$ vector blocks gives the linear automorphism
$U\otimes\mathrm{id}_{\R^n}$ of $(\R^n)^p$, whose absolute determinant
is $|\det U|^n=1$.
It carries the embedding of each slot to that of its image under the
permutation, including the negative diagonal.

We record the normalization in the mixed-volume subspace formula
\cite[Theorem~5.3.1]{Sch}, \cite[Lemma~7 and formula~(20)]{FPS26}.
If $pn$ arguments $\mathcal X$ lie in the first $p$ blocks of
$(\R^n)^{p+q}$ and $\mathcal Y$ consists of the remaining $qn$
arguments, let $\pi$ project onto the last $q$
blocks. Then
\begin{equation}\label{eq:product-blocks}
 \frac{((p+q)n)!}{(n!)^{p+q}}V_{(p+q)n}(\mathcal X,\mathcal Y)
 =\frac{(pn)!}{(n!)^p}V_{pn}(\mathcal X)\,
  \frac{(qn)!}{(n!)^q}V_{qn}(\pi\mathcal Y).
\end{equation}
Indeed, apply the subspace formula with ambient dimension $(p+q)n$
and subspace of dimension $pn$. The factor $\binom{(p+q)n}{pn}^{-1}$
cancels against the factorials. A factor corresponding to zero blocks is interpreted
as one. We shall also use that a mixed volume vanishes if
more than $a$ arguments lie, up to translation, in a common
$a$-dimensional subspace. This follows by scaling these arguments
together by $t$. The volume of their sum with the other arguments
grows at most as $O(t^a)$, so by nonnegativity all coefficients of
higher degree in these arguments vanish.

If $a_i=n$, move that slot to the first coordinate block. Take
its $n$ copies as $\mathcal X$ in \eqref{eq:product-blocks}, with
one block in the first factor. They contribute $|A_i|$. Projection
deletes this block and sends the negative diagonal to the negative
diagonal in the remaining blocks. For equal bodies the numerator
in the quotient defining $1-\delta^{(p)}_{\ap}$ thus loses a factor $|A|$, as does the
denominator since $d_i!=0!=1$. Hence the deficit is preserved.
If some $a_i=0$, all the others equal $n$.
After moving the empty slot to the diagonal we obtain
$v^{(p)}_{\ap}(A)=v_0^p$ for every $A$.

For a list with all $a_i>0$ we delete the slots of multiplicity $n$
and number the remaining slots $0,\ldots,p$ afresh. We call this
the \emph{reduced list}. Its complementary entries are positive and
sum to $n$, so $1\le p\le n-1$.

\paragraph{The complementary partition.}
For fixed $A$ write
\[
 f(d_0,\ldots,d_p)=\frac{v^{(p)}_{\ap}(A)}{\ca v_0^p}
                 =1-\delta^{(p)}_{\ap}(A),\qquad a_i=n-d_i.
\]
Thus $f$ is a symmetric function of the parts of an integer partition
of $n$. As explained in the introduction, zero entries may be suppressed. We set $f(n)=1$.
We shall use
\begin{equation}\label{eq:f-range}
 0<f(\mathbf d)\le1 .
\end{equation}
For the one-part partition this holds by convention. For all other
partitions $d_i<n$. Given any $n$-simplex $T\subseteq A$, monotonicity
and \cite[Theorem~1.5]{FKMW26} with $k_i=d_i$ give
$v^{(p)}_{\ap}(A)\ge v^{(p)}_{\ap}(T)=\ca|T|^p>0$.
For the upper bound apply \cite[Theorem~9, (5)]{FPS26} with
the same multiplicities $a_i$ and multiply by $(pn)!/(n!)^p$. We use this bound
for every partition arising in an expansion, including those with
more parts than the original one.

In II/B/ we took $(\bp)$ to be a permutation of $(\ap)$.
Here we interchange the roles of the two lists, so that the first
list supplies the $a_0$ copies of the diagonal. We allow a second
list $\mathbf b=(b_0,\ldots,b_q)$, with $\sum_j b_j=qn$,
even when $q\ne p$. Write $\mathbf h=(h_0,\ldots,h_q)$ for its
complementary partition, where $h_j=n-b_j$.
Thus the inclusion of \cite[Section~5, (22)--(26)]{FPS26} will be
used in $\R^{(p+q)n}$.

\begin{lemma}[Refinement of one part]\label{lem:refine}
Let $\mathbf d=(d_0,\ldots,d_p)$ and $\mathbf h=(h_0,\ldots,h_q)$
be lists of positive integers, each of sum $n$, with $p,q\ge1$.
Then
\begin{equation}\label{eq:refine}
 f(\mathbf d)f(\mathbf h)
 \le \sum_{\substack{0\le t_j\le h_j\\\sum_j t_j=d_0}}
 \frac{\prod_{j=0}^q\binom{h_j}{t_j}}{\binom n{d_0}}\,
 f(d_1,\ldots,d_p,t_0,\ldots,t_q).
\end{equation}
\end{lemma}

To interpret the coefficients, partition an $n$-element set into
classes of sizes $h_0,\ldots,h_q$. Among its $\binom n{d_0}$
subsets of size $d_0$, precisely $\prod_j\binom{h_j}{t_j}$ meet
the respective classes in $t_0,\ldots,t_q$ elements. Each subset
therefore determines a subdivision of $d_0$ into the positive
$t_j$. The right side of \eqref{eq:refine} is the arithmetic
mean of $f$ for the resulting lists, with one term for each subset.

For example, let $n=6$, $d_0=2$ and $\mathbf h=(4,2)$. There are
$4\cdot2=8$ pairs meeting both classes and $\binom42+\binom22=7$
pairs contained in a single class. Thus the part $2$ is replaced by
$1,1$ with weight $8/15$ and retained with weight $7/15$. If we allow the one-part partition
$\mathbf h=(n)$, the two sides of \eqref{eq:refine} agree by $f(n)=1$.

\begin{proof}
Put $a_i=n-d_i$, $b_j=n-h_j$ and $r=n-d_0$. Here $r$ need
not be the least multiplicity. We construct two nested sets and
compute the mixed volumes with $r$ copies of each. Monotonicity
will give \eqref{eq:refine}. We retain the two evaluations for
Corollary~\ref{lem:prod}.

For $1\le i\le p$ and $1\le j\le q$
let $\ii_i,\jj_j:\R^n\to(\R^n)^{p+q}$ denote the coordinate embeddings
into blocks $i$ and $p+j$, respectively. Let
$\Delta_{p,0}:\R^n\to(\R^n)^{p+q}$ be given by
$\Delta_{p,0}x=(\Delta_px,0)$ and put
\begin{equation}\label{eq:lift-pair}
 K=-\Delta_{p,0}A,\qquad
 L=-\Delta_{p+q}A+\sum_{j=1}^q \jj_jA.
\end{equation}
Then $K\subseteq L$ since
$-\Delta_{p,0}x=-\Delta_{p+q}x+\sum_j\jj_jx$ for every $x\in A$.
The list
\[
 \mathcal C=\big((\ii_iA[a_i])_{1\le i\le p},
       -\Delta_{p+q}A[b_0],(\jj_jA[b_j])_{1\le j\le q}\big)
\]
consists of $(p+q)n-r$ arguments, since
$\sum_{i=1}^p a_i=pn-r$ and $\sum_{j=0}^qb_j=qn$.
Write $\mathbf b=(b_0,\ldots,b_q)$, so
$C_{\mathbf b}=n!/\prod_j h_j!$. For $X_1,\ldots,X_r\in
\mathcal K^{(p+q)n}$ put
\begin{equation}\label{eq:axis-form}
 W(X_1,\ldots,X_r)=
 \frac{((p+q)n)!}{(n!)^{p+q}\,nC_{\mathbf b}v_0^{p+q}}\,
 V_{(p+q)n}(X_1,\ldots,X_r,\mathcal C).
\end{equation}
The normalization is chosen so that one varying argument in
the next lemma gives the first classical quotient.

In \eqref{eq:product-blocks} take $\mathcal X$ to consist of the $r$
copies of $K$ and all $\ii_iA$ arguments. They fill $pn$ positions
and give the factor $v^{(p)}_{\ap}(A)$. Projection to the last $q$
blocks sends $-\Delta_{p+q}A$ to $-\Delta_qA$ and $\jj_jA$ to
the copy of $A$ in block $j$ of $(\R^n)^q$. Hence $\pi\mathcal Y$ gives the factor
$v^{(q)}_{b_0,\ldots,b_q}(A)$. With the normalization in
\eqref{eq:axis-form} we obtain
\begin{equation}\label{eq:pure-A}
 W(K[r])=
 \frac{v^{(p)}_{\ap}(A)v^{(q)}_{b_0,\ldots,b_q}(A)}
      {nC_{\mathbf b}v_0^{p+q}}
 =\frac{\ca}n f(\mathbf d)f(\mathbf h).
\end{equation}
To evaluate $W(L[r])$, expand the $r$ copies of $L$. Suppose that
$h_j-t_j$ of them contribute the $j$th summand of $L$, the negative
diagonal being indexed by $0$. The multiplicity of that summand
becomes $n-t_j$. A negative $t_j$ forces the mixed volume to vanish.
The other complementary entries are $d_1,\ldots,d_p$ and
$\sum_j t_j=n-r=d_0$. In $nW(L[r])/\ca$ the coefficient
of the corresponding $f$ is
\[
 \frac{r!}{\prod_j(h_j-t_j)!}
 \frac{n!}{\prod_{i=1}^p d_i!\prod_j t_j!}
 \frac{d_0!\prod_{i=1}^p d_i!\prod_j h_j!}{(n!)^2}
 =\frac{\prod_j\binom{h_j}{t_j}}{\binom n{d_0}} .
\]
Thus $nW(L[r])/\ca$ is the average on the right of
\eqref{eq:refine}. By \eqref{eq:pure-A} the left side is
$nW(K[r])/\ca$. The inclusion in \eqref{eq:lift-pair} and
monotonicity in each of the $r$ positions prove the inequality.
\end{proof}

\subsection{Recovering the first classical deficit}\label{sec:axis}
Let $\mathbf a$ be a reduced list, ordered so that $a_0=r=\min_i a_i
\ge2$, and write $\delta=\delta^{(p)}_{\ap}(A)$. Thus
$\mathbf d=(n-r,d_1,\ldots,d_p)$ with $\sum_{i=1}^p d_i=r$.
For any second list $\mathbf h=(h_0,\ldots,h_q)$ as in
Lemma~\ref{lem:refine}, use the sets $K,L$ and the form $W$
of \eqref{eq:lift-pair} and \eqref{eq:axis-form}.
Denote by $\mathbf h^{(i)}$ the list in which $h_i$ is replaced by
$h_i-1$ and $1$. As usual we omit any zero part.

To obtain $v_1=V_n(A,-A[n-1])=V_n(A[n-1],-A)$, we want one coordinate block to
contain $n-1$ copies of $A$ when the remaining copy of $K$ is
projected onto it. Block $i$ already contains $n-d_i$ copies of $A$.
Filling all these blocks except for one position therefore requires
exactly $\sum_{i=1}^p d_i-1=r-1$ arguments.

\begin{lemma}[Evaluation at the coordinate copies]\label{lem:axiseval}
Fix $j\in\{1,\ldots,p\}$. Let $\mathcal L_j$ comprise $d_i$
copies of $\ii_iA$ for $1\le i\le p$, $i\ne j$, and $d_j-1$
copies of $\ii_jA$. Then
\begin{equation}\label{eq:axis-formula}
 W(K,\mathcal L_j)=(1-\delta_1(A))f(\mathbf h),\qquad
 W(L,\mathcal L_j)=\sum_{i=0}^q\frac{h_i}{n}f(\mathbf h^{(i)}).
\end{equation}
\end{lemma}
\begin{proof}
The $r-1$ arguments in $\mathcal L_j$ bring the multiplicities of
the first $p$ coordinate embeddings to $n$ except at $j$, where
the multiplicity is $n-1$. Projecting away the $p-1$ blocks of
multiplicity $n$ contributes $|A|^{p-1}$ by \eqref{eq:product-blocks}.
The image of $K$ is $-A$ in block $j$, with zero entries elsewhere.
Apply \eqref{eq:product-blocks} once more with the $n-1$ copies
of $A$ in this block and the image of $K$ as $\mathcal X$. This
gives $V_n(A[n-1],-A)=v_1$. The last $q$ blocks give
$v^{(q)}_{b_0,\ldots,b_q}(A)$ as in \eqref{eq:pure-A}. Thus
\[
 W(K,\mathcal L_j)=
 \frac{v_0^{p-1}v_1 v^{(q)}_{b_0,\ldots,b_q}(A)}
      {n C_{\mathbf b}v_0^{p+q}}=(1-\delta_1(A)) f(\mathbf h).
\]
For $L$, after the first projection we have $q+1$ blocks left.
Expand the single copy of $L$ as in \eqref{eq:lift-pair}. Choosing
summand $i$ increases $b_i$ by one, so its complementary
entry decreases from $h_i$ to $h_i-1$. The $n-1$ copies of
$A$ in block $j$ supply the additional complementary entry $1$.
This gives precisely the list $\mathbf h^{(i)}$. Its multinomial coefficient
is $h_i C_{\mathbf b}$, since $h_i!/(h_i-1)!=h_i$. Its
contribution to $W(L,\mathcal L_j)$ is therefore
$h_i f(\mathbf h^{(i)})/n$.
\end{proof}

\paragraph{Two averages.}
We now express the two evaluations involving $L$ as averages.
For the fixed partition $\mathbf d=(n-r,d_1,\ldots,d_p)$ we have
$d_i\le\min(r,n-r)$ for $i>0$. Regard the second partition
$\mathbf h=(h_0,\ldots,h_q)$ as a partition of $n$ labelled elements
into classes of these sizes.
\begin{itemize}
\item Choose an $r$-element subset uniformly. Remove its elements
from their classes and put them into new classes of sizes
$d_1,\ldots,d_p$. Retain the nonempty remainders of the old
classes. Write $Pf(\mathbf h)$ for the mean of $f$ on the resulting
partitions.
\item Choose one element uniformly and make it a singleton.
If it was already a singleton, the partition is unchanged.
Denote by $\mathbf h^{(i)}$ the partition resulting from choosing an element
in class $i$. Thus the second mean is
$Qf(\mathbf h)=\sum_{i=0}^q(h_i/n) f(\mathbf h^{(i)})$.
\end{itemize}
The operator $P$ depends on the fixed partition $\mathbf d$, whereas $Q$
does not. The order assigned to the chosen elements inside new
classes has no bearing on the multiset of sizes.

\begin{corollary}[The first deficit]\label{lem:prod}
Let $\mathbf a$ be a reduced list with $a_0=r=\min_i a_i\ge2$,
let $\delta=\delta^{(p)}_{\ap}(A)$ and let $\mathbf h$ be any partition of $n$
with at least two parts. Then
\begin{equation}\label{eq:monotone-average}
 Pf(\mathbf h)\ge(1-\delta)f(\mathbf h)>0
\end{equation}
and
\begin{equation}\label{eq:key}
 (1-\delta_1(A)) f(\mathbf h)\ \ge\
 \left(1-\left(1-\frac{(1-\delta)f(\mathbf h)}{Pf(\mathbf h)}\right)^{1/r}\right)
 Qf(\mathbf h) \qquad (r\ge2).
\end{equation}
\end{corollary}
\begin{proof}
The complementary entries $t_i$ in \eqref{eq:refine} count the
elements retained in the old classes after removing $r$ elements.
Thus the mean on its right is $Pf(\mathbf h)$. Since $f(\mathbf d)=1-\delta$,
Lemma~\ref{lem:refine} gives \eqref{eq:monotone-average}.

For \eqref{eq:key} we apply Theorem~\ref{thm:rel} with
$N=(p+q)n$, the sets $K\subseteq L$ in \eqref{eq:lift-pair}
and the positive multiple $W$ of mixed volume in \eqref{eq:axis-form}.
Its $N-r$ fixed arguments are precisely the list $\mathcal C$
in the proof of Lemma~\ref{lem:refine}. By \eqref{eq:pure-A}
and the expansion of $W(L[r])$ at the end of that proof,
\[
 W(K[r])=\frac{\ca}n(1-\delta)f(\mathbf h),\qquad
 W(L[r])=\frac{\ca}n Pf(\mathbf h).
\]
The positivity of $f(\mathbf d)$ and $f(\mathbf h)$ and the inclusion $K\subseteq L$
give
\[
 0<W(K[r])\le W(L,K[r-1])\le W(L[r]).
\]
Hence the hypothesis of Theorem~\ref{thm:rel} holds. For its test
arguments use Lemma~\ref{lem:axiseval} with $j=1$, that is, take
\[
 \mathcal L_1=\big(\ii_1 A[d_1-1], (\ii_i A[d_i])_{2\le i\le p}\big).
\]
There are $(d_1-1)+\sum_{i=2}^p d_i=r-1$ such arguments.
By \eqref{eq:axis-formula},
\[
 W(K,\mathcal L_1)=(1-\delta_1(A))f(\mathbf h),\qquad
 W(L,\mathcal L_1)=Qf(\mathbf h)>0 .
\]
Dividing \eqref{eq:relweak} by $W(L,\mathcal L_1)$ and using the
four evaluations gives
\[
 1-\frac{(1-\delta_1(A))f(\mathbf h)}{Qf(\mathbf h)}
 \le
 \left(1-\frac{(\ca/n)(1-\delta)f(\mathbf h)}
                  {(\ca/n)Pf(\mathbf h)}\right)^{1/r}.
\]
Cancel $\ca/n$ and multiply by $Qf(\mathbf h)$ to obtain \eqref{eq:key}.
\end{proof}

For example, let $2\le r<n$ and $\mathbf d=(n-r,1,\ldots,1)$ with $r$
parts following the first. Take $\mathbf h$ to consist of
$n$ ones. Removing $r$ singletons and inserting $r$ singletons
preserves this partition, as does making any one label a singleton.
Thus $Pf(\mathbf h)=Qf(\mathbf h)=f(\mathbf h)$. Dividing \eqref{eq:key} by $f(\mathbf h)>0$
gives $1-\delta_1(A)\ge 1-\delta^{1/r}$, or equivalently
\begin{equation}\label{eq:ones}
 \delta_1(A)^r\le\delta^{(r)}_{r,n-1,\ldots,n-1}(A).
\end{equation}
For each fixed $r$ the constant one is best possible uniformly over
$n>r$. For $A=-A$ the left side is $(1-1/n)^r$, and the right side
is at most one. This example includes the list with $n$ multiplicities equal
to $n-1$, even though in that case $r$ can exceed $n/2$.

\subsection{How the least multiplicity enters the estimate}\label{comparison:FPS}

Let us first take $q=p$ and $\mathbf h=\mathbf d$. We can now
identify both averages in Corollary~\ref{lem:prod} with quantities
which occurred in I/B/ and II/B/.

\paragraph{The first average.}
In this case $b_i=a_i$, and \eqref{eq:lift-pair} is precisely
\eqref{eq:first-inclusion}. Recall that in II/B/ we expanded the
$b_0$ copies of the larger set by multilinearity. The numbers of
copies chosen from its summands were denoted there by $c_j$.
They are $d_j-t_j$ in \eqref{eq:refine}. Thus the calculation of
\cite[(23)--(26)]{FPS26}, divided by $\ca^2v_0^{2p}$, reads
\begin{equation}\label{eq:fps-square}
 (1-\delta)^2=f(\mathbf d)^2\leq Pf(\mathbf d)\leq1.
\end{equation}

\paragraph{The second average.}
Recall the $p+1$ mixed volumes $w_i$ of I/B/.
Increasing $a_i$ by one and adding an argument of multiplicity
$n-1$ amounts to replacing $d_i$ by $d_i-1,1$. Hence
\[
 w_i=d_i\ca v_0^{p+1}f(\mathbf d^{(i)}),\qquad
 Qf(\mathbf d)=\frac{\sum_{i=0}^p w_i}{n\ca v_0^{p+1}}.
\]
In particular, \eqref{eq:spadesuit} says that $Qf(\mathbf d)=1$
in the equality case, and \eqref{eq:quantspadesuit} gives
\begin{equation}\label{eq:qII}
 0\leq1-Qf(\mathbf d)\leq\frac{2(p+1)}n\ca\delta.
\end{equation}

\paragraph{Where the exponent changes.}
With $D=\Delta_{p+1}A$ and the coordinate embeddings numbered
from $0$ to $p$, as in II/B/, put
\[
 U(X_1,\ldots,X_n)=
 \frac{((p+1)n)!}{(n!)^{p+1}\ca v_0^{p+1}}
 V_{(p+1)n}(X_1,\ldots,X_n,\ii_0A[a_0],\ldots,\ii_pA[a_p]).
\]
The two calculations of II/B/ give
\begin{align*}
 U(D[n])&=f(\mathbf d),&
 U(A^{p+1}[n])&=1,\\
 U(D,-D[n-1])&=n(1-\delta_1)f(\mathbf d),&
 U(A^{p+1},-D[n-1])&=nQf(\mathbf d).
\end{align*}
When $\delta=0$, Lemma~\ref{lem:propagation} gives equality
between the two terms in the second row, as in I/B/.
For arbitrary $\delta$, applying Lemma~\ref{lem:quantprop} and then,
alternatively, \eqref{eq:relweak} to these same two rows gives,
respectively,
\[
 (1-\delta_1)f(\mathbf d)\geq(1-\delta^\gamma)Qf(\mathbf d),
 \qquad
 (1-\delta_1)f(\mathbf d)\geq(1-\delta^{1/n})Qf(\mathbf d).
\]
Let us instead apply Corollary~\ref{lem:prod} to the \emph{first}
inclusion, keeping $\mathbf h=\mathbf d$. By \eqref{eq:fps-square},
\[
 0\leq1-\frac{(1-\delta)f(\mathbf d)}{Pf(\mathbf d)}
 \leq1-(1-\delta)^2=2\delta-\delta^2.
\]
Using \eqref{eq:key}, we thus obtain
\[
 (1-\delta_1)f(\mathbf d)
 \geq\bigl(1-(2\delta-\delta^2)^{1/r}\bigr)Qf(\mathbf d).
\]
Together with \eqref{eq:qII} and $f(\mathbf d)\leq1$, this gives
\begin{equation}\label{eq:intermediate}
 \delta_1\leq (2\delta-\delta^2)^{1/r}
            +\frac{2(p+1)}n\ca\delta.
\end{equation}
Thus, for a fixed list, we already have the desired exponent.

\paragraph{Why allow a different second list?}
The coefficient of $\delta$ in \eqref{eq:intermediate} still
depends on the list. To see the difficulty, put a part $h=d_i\geq2$
first in \eqref{eq:refine} and use $\mathbf d$ also as the second
partition. The event that an $h$-element subset meets the class
of size $h$ in $h-1$ elements and its complement in one element
has probability $h(n-h)/\binom nh$. On this event the resulting
partition is $\mathbf d^{(i)}$. By the same subtraction as in II/B/,
\[
 \frac{h(n-h)}{\binom nh}\bigl(1-f(\mathbf d^{(i)})\bigr)
 \leq 2\delta-\delta^2.
\]
For $h$ close to $n/2$ this probability can be exponentially small.
To avoid dividing by it, we shall choose a second partition for
which we can estimate the two averages in \eqref{eq:key} together.

\subsection{Choosing the auxiliary partition}\label{sec:choice}
After division by $f(\mathbf h)$ the right side of \eqref{eq:key} is
the product of two factors. To bound it from below, we need a lower
bound for $Qf(\mathbf h)/f(\mathbf h)$ and an upper bound for
$1-(1-\delta)f(\mathbf h)/Pf(\mathbf h)$ at the \emph{same} partition.
Lemma~\ref{lem:select} provides both bounds. Its proof uses
\eqref{eq:monotone-average} and also Lemma~\ref{lem:refine} with
the two partitions interchanged. The estimate \eqref{eq:key}
from Theorem~\ref{thm:rel} enters again in \ref{sec:finish}/,
once the partition has been chosen.

Throughout this subsection $\mathbf d$ is fixed, $r\ge3$ is the least
multiplicity, and $\delta=1-f(\mathbf d)$. All probabilities below refer
to uniform choices from finite sets.

\begin{lemma}[Choice of the auxiliary partition]\label{lem:select}
Let $r\ge3$ and $0\le\delta<5^{-r}$. Put
\[
 z=\max\left\{(5r+1)(2r-1),\,8\binom{2r-1}{r-1}\right\}\delta .
\]
There is a partition $\ee$ with at least two parts such that
\begin{equation}\label{eq:select}
 Qf(\ee)\ge(1-z)f(\ee),\qquad
 0\le 1-\frac{(1-\delta)f(\ee)}{Pf(\ee)}\le z.
\end{equation}
\end{lemma}

\begin{proof}
Use only partitions with all parts at most $a=\min(r,n-r)$.
This finite family is preserved by $P$, by $Q$, and by any further
subdivision of an individual part. Every member has at least two
parts. Since dividing a class never increases its largest part,
the refinement in Lemma~\ref{lem:refine} also preserves this family
when applied to one of its members.

\paragraph{Splitting a specified class.}
Let $\ee=(e_0,\ldots,e_q)$ belong to the family. For a part
$h=e_i\ge2$ of $\ee$ apply Lemma~\ref{lem:refine} with $\ee$ as
the first partition, $h$ in its first position, and $\mathbf d$ as the
second partition. The product on the left of \eqref{eq:refine}
is now $(1-\delta)f(\ee)$. On the right we choose an $h$-element
subset from the classes of $\mathbf d$ to subdivide $h$. The probability
of taking $h-1$ elements from its distinguished class of size $n-r$
and one from the other classes is
\begin{equation}\label{eq:pi}
 \pi_h=\frac{r\binom{n-r}{h-1}}{\binom nh}
 =\frac{hr}{n}\prod_{j=1}^{h-1}\left(1-\frac{r-1}{n-j}\right).
\end{equation}
This event replaces $h$ by $h-1,1$. If $M$ bounds $f$ from above
on $\ee$ and on every subdivision of this part, then
\begin{equation}\label{eq:split}
 \pi_h\big(M-f(\ee^{(i)})\big)\le M-(1-\delta)f(\ee),
 \qquad h=e_i .
\end{equation}
Indeed, subtract the mean in \eqref{eq:refine} from $M$. The
result is at most $M-(1-\delta)f(\ee)$. Each term in this mean of
differences is nonnegative, so keeping just the indicated event
gives the left side of \eqref{eq:split}.
In particular if $\delta=0$, a maximizer $\ee$ of $f$ in the family
satisfies $f(\ee)\le Pf(\ee)\le f(\ee)$ by
\eqref{eq:monotone-average} and maximality. Applying
\eqref{eq:split} with $M=f(\ee)$ shows that every split occurring
in $Q$ also has this same value. This proves \eqref{eq:select} at
zero. We now assume $\delta>0$.

\paragraph{The range $n<8r^2$.}
Choose $\ee$ maximizing $f$ on the finite family. By
\eqref{eq:monotone-average} and maximality,
$(1-\delta)f(\ee)\le Pf(\ee)\le f(\ee)$, which gives the second
bound in \eqref{eq:select} with $\delta$ in place of $z$.
For the first take $M=f(\ee)$ in \eqref{eq:split}. Since $n\ge r+h$,
the product in \eqref{eq:pi} is at least its value at $n=r+h$,
which equals $h/\binom{r+h-1}{h-1}$. In particular
\[
 \pi_h\ge\frac{hr}{n\binom{r+h-1}{h-1}}
      \ge\frac{r^2}{n\binom{2r-1}{r-1}} .
\]
For the last inequality the successive ratio of
$h/\binom{r+h-1}{h-1}$ is $(h+1)/(r+h)\le1$, and $h\le r$.
The relative loss from each split is therefore at most
$8\binom{2r-1}{r-1}\delta$. A singleton gives zero loss.
Averaging proves the first inequality of \eqref{eq:select}.

\paragraph{The range $n\ge8r^2$.}
For large $n$ the probability of splitting a specified class of size $h$ into parts $h-1$ and $1$
in \eqref{eq:pi} can be small. We will obtain the mean over most
labels by an exchange in the sample itself. For this purpose we
need to sample an element that was a singleton before the operation.
Maximization with a weight depending on the number of parts ensures
a lower bound on its probability.
Let $N(\mathbf h)$ be the number of parts of $\mathbf h$. Choose a maximizer
$\mathbf h$ of
\[
                    f(\mathbf h)\exp(2\delta N(\mathbf h)).
\]
Write $F=f(\mathbf h)$, let $S$ be a uniform $r$-element subset and let
$Y=Y(S)$ be the resulting partition in the operation defining $P$.
Put $J=N(Y)-N(\mathbf h)$. If $H$ denotes the number of old classes
entirely contained in $S$, then $J=p-H$.
By maximality $f(Y)/F\le e^{-2\delta J}$.
Taking expectations and using
$(1-\delta)F\le Pf(\mathbf h)=\E f(Y)$ from \eqref{eq:monotone-average}
and $p\ge1$, we obtain
\[
 (1-\delta)e^{2\delta}\le \E e^{2\delta H}
 \le 1+2\delta e^{2r\delta}\E H .
\]
The last inequality follows from $0\le H\le r$ and the mean value
theorem. Using $e^{2\delta}\ge1+2\delta$ and $e^{-2r\delta}\ge1-2r\delta$,
we obtain
\[
 \E H\ge\tfrac12(1-2\delta)e^{-2r\delta}
 \ge \tfrac12\big(1-2(r+1)\delta\big)\ge117/250,
\]
because $(r+1)5^{-r}\le4/125$ for $r\ge3$.

There are at most $n/2$ old classes of size at least two.
To exhaust such a class a specified pair in it must be sampled.
This has probability $r(r-1)/(n(n-1))$. The expected number
of such classes exhausted is therefore at most
$r(r-1)/(2(n-1))\le1/16$. The expected number of sampled
singletons is at least $117/250-1/16>2/5$. Choosing $j$ uniformly
in $S$ gives
\begin{equation}\label{eq:singleton}
 \Prob\{j\text{ was a singleton in }\mathbf h\}\ge\frac{2}{5r}.
\end{equation}

\paragraph{Exchanging two labels.}
Choose $k$ uniformly among the $n-r$ elements outside $S$.
Set $S'=(S\setminus\{j\})\cup\{k\}$ and $Y'=Y(S')$. Before
conditioning, $S'$ is uniform by permutation invariance.
Every possible outcome of one step and every subdivision of such
an outcome has at least $N(\mathbf h)-(r-1)$ parts, since at most $r$
classes can disappear and at least one is created. By maximality
$M=e^{2(r-1)\delta}F$ bounds $f$ on all these partitions. Thus
\[
 \E(1-f(Y)/M)=\E(1-f(Y')/M)
 \le 1-(1-\delta)e^{-2(r-1)\delta}\le(2r-1)\delta.
\]
Both random variables are nonnegative. By \eqref{eq:singleton},
conditional on $j$ having been a singleton, the mean of their sum
is at most $5r(2r-1)\delta$. We can therefore fix $S,j$ with this
property of $j$ so that, writing $\ee=Y(S)$,
\begin{equation}\label{eq:ab}
 x=1-f(\ee)/M,\qquad
 y=\E_k[1-f(Y')/M\mid S,j],\qquad
 x+y\le 5r(2r-1)\delta .
\end{equation}
Here the only remaining random choice is the outside element $k$.

The $p$ new class sizes are the same in $Y$ and $Y'$. Among the
old classes the singleton $\{j\}$ reappears and the class containing
$k$ loses one element. At the level of sizes this is exactly the
operation of making $k$ a singleton in $\ee$, also when its
remaining class has size one. Thus $y$ is the mean relative loss
from $M$ for the $n-r$ labels in the old classes of $\ee$.

For a new class of size $2\le h\le r$, the product in
\eqref{eq:pi} is at least
$1-(h-1)(r-1)/(n-h+1)\ge1/2$. Hence $\pi_h\ge r/n$.
By \eqref{eq:split} the loss $1-f(\ee^{(i)})/M$ for this class
is at most $(n/r)(x+\delta)$. This bound also holds for a new
singleton, whose loss from $M$ is $x$. There are $r$ labels
in the new classes, so
\[
 1-Qf(\ee)/M\le \frac{n-r}{n}y+\frac rn\,\frac nr(x+\delta)
 \le (5r+1)(2r-1)\delta .
\]
Since $0<f(\ee)\le M$, we have
$1-Qf(\ee)/f(\ee)\le 1-Qf(\ee)/M$. This proves the first bound
in \eqref{eq:select}.

Every outcome of a further step starting at $\ee$ has at least
$N(\mathbf h)-2(r-1)$ parts. Thus $Pf(\ee)\le e^{4(r-1)\delta}F=e^{2(r-1)\delta}M$.
This gives
\[
 1-\frac{(1-\delta)f(\ee)}{Pf(\ee)}
 \le1-(1-\delta)(1-x)e^{-2(r-1)\delta}
 \le x+(2r-1)\delta\le(5r+1)(2r-1)\delta .
\]
Nonnegativity follows from \eqref{eq:monotone-average}.
\end{proof}

\subsection{Proof of the global estimates}\label{sec:finish}
\begin{proof}[Proof of Theorem~\ref{thm:main}, upper estimates]
After deletion of slots of multiplicity $n$,
the case $r=1$ gives the complementary partition $(n-1,1)$, hence
$\delta=\delta_1(A)$. For $r=2$ the other parts following $n-2$
are either $1,1$ or $2$. Equation~\eqref{eq:ones} proves the assertion
in the first case. In the second the reduced multiplicities are
$(2,n-2)$, with $n-2\ge2$ by minimality of $r$. Thus
$\delta=\delta_2(A)$ and Proposition~\ref{prop:axistwo} in
Appendix~\ref{sec:reuse} gives $\delta_1(A)^2\le\delta$.

Suppose $r\ge3$. When $\delta\ge5^{-r}$ the desired estimate for
$\delta_1$ follows from $\delta_1\le1$. Otherwise take $\ee$ and $z$
from Lemma~\ref{lem:select}. For every $r\ge3$ we have
\begin{equation}\label{eq:check}
 \max\left\{(5r+1)(2r-1),8\binom{2r-1}{r-1}\right\}
 \le (135/31)^r .
\end{equation}
At $r=3$ both entries are $80<(135/31)^3$. Each grows by a
factor at most four at every step. Indeed the ratio for the
first is at most $(21/16)(7/5)$, and for the second it is
$2(2r+1)/(r+1)$. Thus $0\le z<1$. We now combine
Corollary~\ref{lem:prod} with Lemma~\ref{lem:select}. Set $\mathbf h=\ee$
in \eqref{eq:key} and divide by $f(\ee)>0$. The second bound in
\eqref{eq:select} controls the loss under the root, and the first
controls the remaining factor. Hence
\[
 1-\delta_1(A)\ge
 \left(1-\left(1-\frac{(1-\delta)f(\ee)}{Pf(\ee)}\right)^{1/r}\right)
 \frac{Qf(\ee)}{f(\ee)}
 \ge (1-z^{1/r})(1-z).
\]
With $t=z^{1/r}$,
\[
 \delta_1(A)\le1-(1-z)(1-t)
 =t\big(1+t^{r-1}(1-t)\big)
 \le\frac{31}{27}t\le5\delta^{1/r}.
\]
We used $t^{r-1}(1-t)\le t^2(1-t)\le4/27$ on $[0,1]$ and
$t\le(135/31)\delta^{1/r}$ from \eqref{eq:check}.
This proves \eqref{eq:first} in all cases. Substitution in
\eqref{eq:endpoint-global} of Proposition~\ref{lem:endglobal}
gives \eqref{eq:global}.
\end{proof}

\subsection{Optimality of the exponent and the linear dependence on dimension}\label{sec:sharp}
\paragraph{Why the exponent cannot be increased.}
For $0<t<1$ let $P=\conv\{0,e_1,\ldots,e_n\}$, where the $e_i$
are the standard basis vectors in $\R^n$. Put
$F=\conv\{e_1,\ldots,e_n\}$ and $A_t=\conv(F\cup tF)$.
Thus $P=A_t\cup tP$ with intersection $tF$.
Holding all slots but one fixed, denote the resulting function
of the remaining body by $\Phi$. If its multiplicity is $m$, then
\begin{equation}\label{eq:valcut}
 \Phi(A_t)=(1-t^m)\Phi(P)+t^m\Phi(F).
\end{equation}
Indeed, mixed volume is a valuation in a repeated argument
\cite[Chapter~5]{Sch}. In this instance, if $D$ denotes the
embedding of the slot, then for every Minkowski sum $Z$ of the
other scaled arguments,
\[
 (Z+DA_t)\cap(Z+D(tP))=Z+D(tF).
\]
For a point with two representations $z_1+Dx_1=z_2+Dx_2$,
$x_1\in A_t$, $x_2\in tP$, the segment $[x_1,x_2]$ meets $tF$.
Take that convex combination also of $z_1,z_2$. The reverse
inclusion follows by monotonicity. The corresponding union is
$Z+DP$. Apply additivity of volume, including a common positive
scale on $D$, and compare the coefficients for the given list.
Homogeneity of degree $m$ proves \eqref{eq:valcut}.

Apply \eqref{eq:valcut} in all slots and retain only the term
with $P$ in each. Using $|A_t|=(1-t^n)|P|$ yields
\[
 1-\delta^{(p)}_{\ap}(A_t)\ge
 \frac{\prod_i(1-t^{a_i})}{(1-t^n)^p},\qquad
 \delta^{(p)}_{\ap}(A_t)\le\sum_i t^{a_i}\le(p+1)t^r .
\]
A simplex of maximum volume in $A_t$ has volume $(1-t)|P|$.
To see this, maximize the absolute affine determinant one vertex
at a time. Convexity in each argument permits choosing all vertices
from $\{e_i,te_i:1\le i\le n\}$. Every nondegenerate choice of $n+1$
points meets all $n$ axes, since omitting one confines the simplex
to a hyperplane. Precisely one axis occurs twice. Subtract the
two columns on this axis in the determinant with a last row of
ones. Expansion in that difference gives volume
$(1-t)t^j|P|$, where $j$ of the other points are at distance $t$
from the origin. The maximum is attained for $j=0$.
Consequently
\[
 \bm(A_t,S_n)-1\ge
 \left(\frac{1-t^n}{1-t}\right)^{1/n}-1
 =\frac tn+O(t^2).
\]
At fixed $n$ this excludes any exponent larger than $1/r$ in
\eqref{eq:global}, and hence also in \eqref{eq:first} by
Proposition~\ref{lem:endglobal}.

\paragraph{A lower bound for the global coefficient.}
Take $A=-A$. If $S\subseteq A\subseteq z+\lambda S$, then
$-S\subseteq z+\lambda S$. Every simplex $S$ has $ q(S)=n$.
Indeed translate its centroid to zero and, for each vertex $v_i$,
take the negative of that vertex. Its quotient by $n$ is the
centroid of the opposite facet. This gives $-S\subseteq nS$.
For the reverse bound take the normalized facet normals $\nu_i$
of Section~\ref{sec:end}. Adding the support inequalities for
$-S\subseteq z+\lambda S$ gives
$\lambda\ge\sum_i h_S(-\nu_i)=(n+1)-\sum_i h_S(\nu_i)=n$.
Hence $\bm(A,S_n)-1\ge n-1$. Since $\delta^{(p)}_{\ap}(A)\le1$,
the least coefficient of $\bigl(\delta^{(p)}_{\ap}(A)\bigr)^{1/r}$ is at least $n-1$.
This completes the proof of Theorem~\ref{thm:main}.

\medskip
\noindent\emph{Remark.}
The last argument concerns a bound valid for all values of the
deficit. For fixed $n$ and a fixed list, the leading coefficient
as the deficit tends to zero can be much smaller. If $s$ denotes
the number of occurrences of $r$ in the list, the local coefficient
is $(n/(sr))^{1/r}$ by Theorem~\ref{thm:local} in Appendix~\ref{sec:local}.
For example, for the classical second index it is $\sqrt{n/2}$
when $n\geq5$.

\appendix
\renewcommand{\headsection}{Appendix \thesection.}
\section{A sharp comparison of the first two classical deficits}\label{sec:reuse}

For the complementary partition $(n-2,2)$ we choose the second
partition among those with parts of size one or two. We first
determine how far Corollary~\ref{lem:prod} takes us with this choice.
The remaining estimate uses a three-body inequality to account for
the change in the average $Qf$ when a pair is split.

\begin{proposition}[The second classical index]\label{prop:axistwo}
For a convex body $A\subset\R^n$, $n\ge4$,
\begin{equation}\label{eq:two-classical}
 \delta_1(A)^2\le\delta_2(A).
\end{equation}
The coefficient one is optimal uniformly in $n$.
\end{proposition}

We shall use the inequality $(\mathrm{Sch})$ of II/ once more.
This time we shall need a term which we dropped in the proof of
Lemma~\ref{lem:quantprop}.
Let $W$ be a positive multiple of mixed volume with two variable
arguments, and suppose $W(L,L)>0$.
Put $a=W(K,K)/W(L,L)$ and $b=W(K,L)/W(L,L)$. Schneider's
three-body inequality \cite[p.~295, (8)]{SchAF}, in the form of
Fradelizi, Giannopoulos and Meyer \cite[p.~161, Lemma~2.1]{FGM},
gives, after division by $W(L,L)^2$,
\begin{equation}\label{eq:af-primitive}
 \big|W(K,L_1)-bW(L,L_1)\big|^2
 \le (b^2-a)\bigl(W(L,L_1)^2-W(L,L)W(L_1,L_1)\bigr).
\end{equation}
The inequality \eqref{eq:af-primitive} itself requires no inclusion
between $K$ and $L$. It holds also for lower-dimensional arguments by
adding a small Euclidean ball to each set and using continuity.
One can also deduce the formula directly. For $D=X-Y$ put
$W(D,Z)=W(X,Z)-W(Y,Z)$ and extend bilinearly. With
$L_\eta=L+\eta Y$, $\eta>0$, the support function
$h_{L_\eta}+t(h_X-h_Y)$ represents $L+tX+(\eta-t)Y$ for
$0\le t\le\eta$. Applying Alexandrov--Fenchel to this body and
$L_\eta$ and cancelling the constant and linear terms gives
$W(D,L_\eta)^2\ge W(L_\eta,L_\eta)W(D,D)$. Let $\eta\downarrow0$.
Thus the form $W(X,L)W(Y,L)-W(L,L)W(X,Y)$ is positive semidefinite
on differences of support functions, and Cauchy--Schwarz gives
\eqref{eq:af-primitive}.

The relation to Theorem~\ref{thm:rel} is particularly simple here.
If $K\subseteq L$ and $a>0$, then $\sqrt a\le b\le1$ by
Alexandrov--Fenchel and monotonicity. Dropping the term
$W(L,L)W(L_1,L_1)$ from the second factor in \eqref{eq:af-primitive}
gives
\[
 W(K,L_1)\ge \bigl(b-\sqrt{b^2-a}\bigr)W(L,L_1)
 \ge \bigl(1-\sqrt{1-a}\bigr) W(L,L_1),
\]
since $b-\sqrt{b^2-a}=a/(b+\sqrt{b^2-a})$.
This is precisely \eqref{eq:relweak} for $r=2$. For $a=0$ it
follows from nonnegativity. Thus the two-variable case of
Corollary~\ref{lem:prod} also follows directly from
\eqref{eq:af-primitive}. We shall need the term $W(L_1,L_1)$
in the proof below.

\begin{proof}[Proof of Proposition~\ref{prop:axistwo}]
Take $\mathbf d=(n-2,2)$, $t=\sqrt{\delta_2(A)}$ and $\delta=t^2$.
Thus $0\le t<1$. Use $K,L,W$ from \eqref{eq:lift-pair} and
\eqref{eq:axis-form}, and $L_1=\ii_1A$ as the only test in
$\mathcal L_1$. For $0\le j\le\lfloor n/2\rfloor$
let $\mathbf h_j$ consist of $j$ entries equal to two and $n-2j$
entries equal to one. Write $g_j=f(\mathbf h_j)$ and choose $j$ for
which $g_j$ is largest. We take $\mathbf h=\mathbf h_j$. Every
outcome on the right of \eqref{eq:refine} consists of ones and twos,
so $Pf(\mathbf h_j)\le g_j$. The two evaluations in the proof of
Corollary~\ref{lem:prod} give
\[
 W(K,K)=\frac{n-1}{2}(1-t^2)g_j,\qquad
 W(L,L)=\frac{n-1}{2}Pf(\mathbf h_j)\le\frac{n-1}{2}g_j,
\]
where $\ca/n=\binom n2/n=(n-1)/2$. Thus
$0\le1-W(K,K)/W(L,L)\le t^2$. Corollary~\ref{lem:prod},
specifically \eqref{eq:key} with $r=2$, now yields
\begin{equation}\label{eq:two-form}
 (1-\delta_1(A))g_j=W(K,L_1)\ge(1-t)W(L,L_1)
                         =(1-t)Qf(\mathbf h_j).
\end{equation}
If $j=0$, all labels are singletons and $Qf(\mathbf h_0)=g_0$.
Dividing by $g_0>0$ proves $\delta_1(A)\le t$ in this case.

\emph{The losses from splitting pairs.}
Suppose $j\ge1$. Splitting off one unit from a part of size two
produces $\mathbf h_{j-1}$, whereas a part of size one gives the
same list. Hence \eqref{eq:axis-formula} gives
\begin{equation}\label{eq:pair-loss}
 W(L,L_1)=(1-\theta)g_j,\qquad
 \theta=\frac{2j}{n}\left(1-\frac{g_{j-1}}{g_j}\right).
\end{equation}
By maximality $\theta\ge0$. Substitution in \eqref{eq:two-form}
gives $\delta_1(A)\le t+(1-t)\theta$. This proves the assertion
when $\theta=0$. For $\theta>0$ we shall use the effect of the
same split on $W(L,L)$ and retain the quadratic term in
\eqref{eq:af-primitive}.

We first show that $\theta\le j/n$.
Indeed, consider two parts
equal to one in $\mathbf h_{j-1}$. The associated multiplicities
are $n-1,n-1$. Keeping all other arguments fixed, apply the
Alexandrov--Fenchel inequality to one copy from each of these
two groups. The two mixed volumes on the right have multiplicities
$n,n-2$ and $n-2,n$. They are equal by permutation, and deletion
of the full group gives the list $\mathbf h_j$. Thus the higher-order mixed volume, normalized as in I/B/, on the left before squaring is at least
$|A|$ times that for $\mathbf h_j$. The multinomial coefficient for
$\mathbf h_{j-1}$ is twice that for $\mathbf h_j$. Division by the
simplex values gives $2g_{j-1}\ge g_j$.

Each subset of size $n-2$ in \eqref{eq:refine} omits two elements.
If they belong to distinct classes of size two, two pairs are
replaced by two singletons and a new pair is added. The resulting
list is $\mathbf h_{j-1}$. There are $\binom j2$ choices of the
two classes and two choices of an element in each class. The total
weight of these subsets is
\[
 \frac{4\binom j2}{\binom n2}=\frac{2j}{n}\,c,\qquad
 c=\frac{2(j-1)}{n-1}.
\]
Each of the other outcomes has value at most $g_j$. It follows
from \eqref{eq:pair-loss} and monotonicity that
\begin{equation}\label{eq:pair-second}
 (1-t^2)\frac{n-1}2g_j=W(K,K)\le W(L,L)
 \le(1-c\theta)\frac{n-1}2g_j .
\end{equation}
In particular $c\theta\le t^2$. For small $j$ this gives little
information about $\theta$ itself. A further bound follows by using
the lists in the opposite order.

Interchange the lists in \eqref{eq:refine}, placing one of the
parts of size two of $\mathbf h_j$ first. Of the $\binom n2$ pairs
in the two classes of sizes $n-2$ and $2$, precisely $2(n-2)$ meet
both classes. These give $\mathbf h_{j-1}$ with total weight
$\pi=4(n-2)/(n(n-1))$. All other pairs give $\mathbf h_j$. Hence
\[
 (1-\delta)g_j\le (1-\pi)g_j+\pi g_{j-1},\qquad
 \theta\le\frac{j(n-1)}{2(n-2)}t^2.
\]
We have thus obtained the three bounds
\begin{equation}\label{eq:pair-constraints}
 0\le\theta\le j/n,\qquad c\theta\le t^2,\qquad
 \theta\le\frac{j(n-1)}{2(n-2)}t^2 .
\end{equation}
The last bound shows that the remaining case $\theta>0$ requires
$0<t<1$.

\emph{Using the full three-body inequality.}
Now $L_1=\ii_1A$. Its two copies in $W(L_1,L_1)$ bring the first coordinate
multiplicity to $n$. Deleting the full group gives $W(L_1,L_1)=g_j/n$.
Set
\[
 h=\frac{n-1}{2n},\qquad u=1-t^2,\qquad s=1-c\theta .
\]
Thus $0<u\le s$. In \eqref{eq:af-primitive} interchange $K$ and
$L$, so the denominator is $W(K,K)>0$.
The three-body inequality itself requires no inclusion. In
unnormalized form its upper estimate reads
\[
\begin{aligned}
 W(K,K)W(L,L_1)
 &\le W(K,L)W(K,L_1)\\
 &\quad+\sqrt{W(K,L)^2-W(K,K)W(L,L)}\\
 &\qquad{}\cdot\sqrt{W(K,L_1)^2-W(K,K)W(L_1,L_1)} .
\end{aligned}
\]
Since $W(K,L)\le W(L,L)$, the first radicand is bounded by
$W(L,L)\big(W(L,L)-W(K,K)\big)$. Use \eqref{eq:pair-second} for
both factors. Substituting \eqref{eq:pair-loss} and
$W(K,L_1)=(1-\delta_1(A))g_j$, and dividing by $(n-1)g_j^2/2$, gives
\begin{equation}\label{eq:pair-root}
 u(1-\theta)\le s(1-\delta_1(A))
       +\sqrt{s(s-u)}\,\sqrt{(1-\delta_1(A))^2-hu}.
\end{equation}
Here $hu=W(K,K)W(L_1,L_1)/g_j^2$.

Suppose that $\delta_1(A)>t$. Then $(1-t)^2>hu$, by
Alexandrov--Fenchel for $K,L_1$. Thus $t<(1-h)/(1+h)<1/2$, since
$n\ge4$. Replacing $\delta_1(A)$ by $t$ strictly increases the
right side of \eqref{eq:pair-root}. Division by $1-t$ now gives
\begin{equation}\label{eq:pair-contradiction}
 (1-\theta)(1+t)-s
 <\sqrt{s(s-u)}\,\sqrt{1-h\frac{1+t}{1-t}} .
\end{equation}
The left side is nonnegative. For $j\ge2$ we have $\theta\le j/n\le c$,
so $\theta^2\le c\theta\le t^2$ and
\[
 (1-\theta)(1+t)-s=(t-\theta)(1-\theta)+\theta(c-\theta)\ge0 .
\]
For $j=1$ we have $c=0$ and $\theta\le3t^2/4$ by
\eqref{eq:pair-constraints}, whence $t-(1+t)\theta>0$.

Squaring \eqref{eq:pair-contradiction} and using $s-u=t^2-c\theta$
therefore gives
\begin{equation}\label{eq:pair-impossible}
 (t-\theta)^2<(t^2-c\theta)\left(\frac{(1-\theta)^2}s-h\right).
\end{equation}
Indeed, the left square minus the right square in
\eqref{eq:pair-contradiction} is $s(1+t)/(1-t)$ times the difference
of the two sides in \eqref{eq:pair-impossible}.

\emph{The scalar comparison.}
We show that \eqref{eq:pair-constraints} excludes
\eqref{eq:pair-impossible}. The useful identity is
\[
 \frac{(1-\theta)^2}s
 =1-\theta-\frac{(1-c)(1-\theta)}{1-c\theta}\,\theta .
\]
It gives the bound $1-\lambda\theta$ with $\lambda=1$ in all
cases. If $2j(j-1)<n-1$, we use $\lambda=4/3$. Indeed, then
$c\le1/2$ and $j/n\le1/3$ by $n\ge4$ and $n\ge2j(j-1)+2$,
so $(1-c)(1-\theta)\ge1/3$.

First suppose $2\lambda j(j-1)\ge n-1$. Then
$\theta\le c(h+\lambda\theta)$. To see this, note that
$ch=(j-1)/n$ and $\lambda cj\ge1$, so
$(1-\lambda c)\theta\le(j-1)/n$ by $\theta\le j/n$
if $1-\lambda c\ge0$, and also if $1-\lambda c<0$.
Consequently Cauchy's inequality gives
\[
 \theta+\sqrt{(t^2-c\theta)(1-h-\lambda\theta)}
 \le\sqrt{c\theta(h+\lambda\theta)}
          +\sqrt{(t^2-c\theta)(1-h-\lambda\theta)}
 \le t .
\]
Both weights $h+\lambda\theta$ and $1-h-\lambda\theta$ are
nonnegative by the bounds on $\theta$. This contradicts
\eqref{eq:pair-impossible}.

It remains to consider $2\lambda j(j-1)<n-1$, necessarily with
$\lambda=4/3$. Here the last bound of \eqref{eq:pair-constraints}
is needed. Put $z=\theta/t$. The first and last bounds there imply
\[
 \frac{c\theta}{t^2}\ge\frac{cn}{j}z^2,\qquad
 \theta\ge\frac{2(n-2)}{j(n-1)}z^2.
\]
Using $\theta\le j/n$ in the term multiplied by $c\theta/t^2$,
we obtain
\[
\begin{aligned}
 \left(1-\frac{c\theta}{t^2}\right)(1-h-\lambda\theta)
 &\le1-h-\left[\frac{2\lambda(n-2)}{j(n-1)}
     +\frac{cn}j\left(1-h-\frac{\lambda j}n\right)\right]z^2\\
 &\le1-h-\frac{1-h}{h}z^2 .
\end{aligned}
\]
For the last inequality, subtract $(1-h)/h$ from the bracket and
multiply by $3j(n-1)$. The result is $5n-19-8j(j-1)$, which is
nonnegative. Indeed, $n\ge4$ for $j=1$, and $n\ge7$ for $j=2$
in this case. For $j\ge3$ use $n>1+8j(j-1)/3$.
Finally,
\[
 (1-z)^2-\left(1-h-\frac{1-h}{h}z^2\right)=\frac{(z-h)^2}{h}\ge0 .
\]
Multiplication by $t^2$ contradicts \eqref{eq:pair-impossible}
also in this case. This proves \eqref{eq:two-classical}.
For a centrally symmetric $A$ the left side of \eqref{eq:two-classical}
equals $(1-1/n)^2$ and the right side is at most one. Letting
$n\to\infty$ proves the final assertion.
\end{proof}

\section{The sharp local Banach--Mazur constant}\label{sec:local}

We return to the remark at the end of IV/H/. We now fix both the
dimension and the list of multiplicities.

\begin{theorem}\label{thm:local}
Let $1\leq a_0,\ldots,a_p\leq n$ be integers summing to $pn$, with $p\geq1$.
Put $r=\min_i a_i$ and $s=\#\{i:a_i=r\}$. Then
\begin{equation}\label{eq:local}
 \limsup_{\delta^{(p)}_{\ap}(A)\downarrow0}
 \frac{\bm(A,S_n)-1}{\bigl(\delta^{(p)}_{\ap}(A)\bigr)^{1/r}}
 =\left(\frac{n}{sr}\right)^{1/r}.
\end{equation}
The quotient tends to this value for the truncated simplices of IV/H/.
\end{theorem}

We take the upper limit over convex bodies of positive deficit.
As in IV/C/, we may delete all slots of multiplicity $n$, preserving
$r$, $s$ and $\delta=\delta^{(p)}_{\ap}(A)$. In particular $r<n$.
All implied constants may depend on $n$ and the reduced list.

For $r\geq2$ we first enclose $A$ in a simplex $P$ of relative
volume excess $O(\delta)$. We then choose cuts at the vertices of
$P$ which measure how much we have to shrink $P$ to fit a translate
inside $A$. Each of the $s$ slots of multiplicity $r$ contributes
to the leading term in the estimate of the loss due to these cuts.

\paragraph{Inscribing a homothet.}
Given a simplex $P\supseteq A$, use its vertex coordinates to identify
$P$ with $\conv\{e_0,\ldots,e_n\}$ in the hyperplane $\sum_j x_j=1$.
Put
\begin{equation}\label{eq:B-ell}
 \ell=\min_{p_0,\ldots,p_n\in A}\sum_{j=0}^n\max_{i\ne j}(p_i)_j .
\end{equation}
For a minimizing tuple put $z_j=\max_{i\ne j}(p_i)_j$.
For any $u\in\R^{n+1}$ choose $i$ with $u_i=\max_j u_j$. Then
\[
 \langle u,p_i\rangle
 =u_i-\sum_{j\ne i}(u_i-u_j)(p_i)_j
 \geq \langle u,z\rangle+(1-\ell)u_i .
\]
Thus, whenever $\ell<1$, comparison of support functions gives
\begin{equation}\label{eq:B-distance}
 z+(1-\ell)P\subseteq A\subseteq P,\qquad
 \bm(A,S_n)-1\leq\frac{\ell}{1-\ell}.
\end{equation}
Choosing $p_i$ maximizing the $i$th coordinate gives
$\ell\leq\sum_i(1-\max_A x_i)$, since this sum adds up all the
off-diagonal entries of the tuple.

\paragraph{The upper bound when $r=1$.}
The reduced list is $(1,n-1)$ up to permutation, so $\delta=\delta_1$.
For $n\geq3$ we have $s=1$. Since $n-q(A)\leq n\delta$, we may use
the contact simplex of Lemma~\ref{lem:contacts} for small $\delta$.
By \eqref{eq:contact-gaps}, $\ell\leq n-q(A)\leq n\delta$.
Thus \eqref{eq:B-distance} gives the required upper bound $n$.

When $n=2$ we have $s=2$ and need the coefficient one.
Let $T\subseteq A$ be a triangle of maximum area, with vertex
coordinates $\lambda_i$ and opposite sides $F_i$. Replacing vertex
$i$ by $x\in A$ gives $|\lambda_i(x)|\leq1$. Write
$\alpha_i=-\min_A\lambda_i$ and $H=\sum_i\alpha_i$.
By Lemma~\ref{lem:outer-dilation},
\[
 \bm(A,S_2)-1\leq H,\qquad V_2(A,T)=(1+H)|T|.
\]
For each $i$, the triangle with base $F_i$ and apex a minimizer of
$\lambda_i$ has area $\alpha_i|T|$. These triangles have disjoint interiors,
since two negative coordinates would force the third to exceed one.
Hence $1+H\leq |A|/|T|\leq\bm(A,S_2)^2$ by maximality of $|T|$.
In particular $H\to0$ by \eqref{eq:endpoint-global}.

Since $\max_A\lambda_i=1$, the facet and segment projection formulas give
\[
 V_2(A,-T)=V_2(-A,T)=2|T|,\qquad
 V_2(A,F_i)=(1+\alpha_i)|T|.
\]
Indeed, for the normalized normals of III/B/ we have
$h_{-A}(\nu_i)=1-h_T(\nu_i)$ and $w(A,\nu_i)=1+\alpha_i$.
Order the values of $\langle u,\cdot\rangle$ at the vertices of $T$
as $c-a,c,c+b$, where $a,b\geq0$, and let $i,j$ be the first and
last indices. For $x\in A$,
\[
 \langle u,x\rangle=c-a\lambda_i(x)+b\lambda_j(x)\geq c-a-b\alpha_j .
\]
As $b=h_T(u)-h_{F_j}(u)$, this gives
$h_{-A}-h_{-T}\leq\sum_j\alpha_j(h_T-h_{F_j})$.
Integrating against half the surface area measure of $A$ yields
\[
 V_2(A,-A)\leq\Bigl(2+\sum_j\alpha_j(H-\alpha_j)\Bigr)|T|,
 \qquad
 \delta_1\geq1-\frac{2+H^2}{2(1+H)}=H-O(H^2).
\]
Together with $\bm(A,S_2)-1\leq H$, this settles the planar upper bound.

\paragraph{An enclosing simplex when $r\geq2$.}
For the rest of the upper bound put $t=\delta^{1/r}$.
We first show that there is a simplex $P$ such that
\begin{equation}\label{eq:B-volume}
 A\subseteq P,\qquad 1-|A|/|P|=O(t^r).
\end{equation}
The order $t^r$ here will be important when estimating the loss
due to a cut.

Recall the estimates for the $w_\ell$ just before
\eqref{eq:quantspadesuit} in II/B/. Taking any one of them and
deleting full slots gives a list of complementary entries
$(1,b_1,\ldots,b_k)$ with $\sum_i b_i=n-1$ and relative deficit
$\beta=O(\delta)$. Indeed, the first multiplicity in $w_\ell$ is
$n-1$, and its relative deficit is at most $2\ca\delta/d_\ell$,
where $d_\ell=n-a_\ell>0$.

There is a compact convex set $M\subseteq\R^n$ such that, for every
compact convex $X\subseteq\R^n$,
\begin{equation}\label{eq:B-composite}
 V_n(M,X[n-1])=\frac{(kn)!}{(n!)^k}V_{kn}
 \bigl(\Delta_k X[n-1],\ii_1 A[n-b_1],\ldots,\ii_k A[n-b_k]\bigr).
\end{equation}
For $k=1$ take $M=A$. Otherwise apply the determinant-one map
\[
 (z_1,\ldots,z_k)\longmapsto(z_1-z_k,\ldots,z_{k-1}-z_k,z_k).
\]
The diagonal becomes the last coordinate block and there are
$(k-1)n+1$ fixed arguments. The composite-body theorem of Esterov
and Khovanskii \cite[Definition~5 and Theorem~3]{EK} represents
$(kn)!$ times this mixed volume as $n!\,V_n(B,X[n-1])$.
Thus $M=(n!)^{1-k}B$ gives \eqref{eq:B-composite}.

Taking $X=-A$ and then $X=A$ gives, with
$H=(n-1)!\,|A|^k/\prod_{i=1}^k b_i!$,
\[
 V_n(-M,A[n-1])=n(1-\beta)H,\qquad V_n(M,A[n-1])\leq H .
\]
The equality is the definition of $\beta$. For the inequality,
enlarge $\Delta_k A$ to $A^k$ and expand as in II/B/.
Exactly $b_i$ of the $n-1$ new arguments must go to block $i$.
The first mixed volume is positive, so $M$ is not a singleton.
By monotonicity $q(M)\geq n(1-\beta)>n-1$ for small $t$.
For the contact simplex $U$ of $M$, \eqref{eq:contact-gaps} and
\eqref{eq:B-distance} put a translate of $(1-n\beta)U$ inside $M$.
Consequently, writing $V=V_n(U,A[n-1])$, we have
\[
 V_n(-U,A[n-1])\geq n(1-\beta)(1-n\beta)V .
\]

We now pass from $U\supseteq M$ to a simplex containing $A$.
Write $p_j$ for the vertices of $U$ and $S_A$ for the surface
area measure of $A$. Partition the unit sphere into Borel sets $D_i$
according to the least index $i$ minimizing $\langle p_i,u\rangle$.
Put
\[
 R_{ij}=\frac1{nV}\int_{D_i}\bigl(h_U(u)-\langle p_j,u\rangle\bigr)\,dS_A(u),
 \qquad
 \lambda_i(x)=\frac1{n|A|}\int_{D_i}
       \bigl(h_A(u)-\langle x,u\rangle\bigr)\,dS_A(u).
\]
Since $\int u\,dS_A=0$ and $\int h_X\,dS_A=nV_n(X,A[n-1])$,
the nonnegative matrix $R$ has column sums one and
\[
 \sum_i(1-R_{ii})=n-\frac{V_n(-U,A[n-1])}{V}=O(\beta).
\]
Indeed, the diagonal integrands are $h_U(u)+h_U(-u)$ on $D_i$.
Thus $R=I+O(\beta)$ entrywise and $\det R=1+O(\beta)>0$.

The affine functions $\lambda_i$ sum to one and are nonnegative on $A$.
In the vertex coordinates $y$ of $U$, substituting $x=\sum_j y_jp_j$
gives $\lambda(x)=(V/|A|)Ry+c$ for a fixed vector $c$.
Since $R$ preserves coordinate sums, its determinant on the space of
coordinate sum zero is $\det R$. Thus the $\lambda_i$ are the vertex
coordinates of a simplex $P=\{x:\lambda_i(x)\geq0\ \forall i\}$
containing $A$. Both coordinate maps take their respective simplices onto the
standard simplex. Hence $|U|/|P|=(V/|A|)^n\det R$, and Minkowski's
first inequality gives
\[
 \frac{|A|}{|P|}=\frac{V^n}{|U|\,|A|^{n-1}}\det R\geq\det R .
\]
This proves \eqref{eq:B-volume}.

\paragraph{Varying a single slot.}
Write $G(X_0,\ldots,X_p)=v^{(p)}_{\ap}(X_0,\ldots,X_p)$ as in
\eqref{eq:Ggeneral}, and $G(X)=G(X,\ldots,X)$. In particular
$G(P)=\ca |P|^p$. If the varying slot has multiplicity $m$ and
all other arguments are $P$, then
\begin{equation}\label{eq:B-slot}
 \frac{G(P,\ldots,X,\ldots,P)}{G(P)}
 =\frac{V_n(P[n-m],-X[m])}{\binom nm |P|}
 =:\Psi_m(X).
\end{equation}
Indeed, by IV/C/ we may put $X$ on the negative diagonal. By affine
invariance take $P=\conv\{0,e_1,\ldots,e_n\}\subseteq\R^n$.
Apply the map used for \eqref{eq:B-composite}, with $p$ in place
of $k$, to $\lambda_1P\times\cdots\times\lambda_pP$.
The fibre over $(x_1,\ldots,x_{p-1})$ is
\[
 \lambda_pP\cap\bigcap_{1\leq j<p}(\lambda_jP-x_j).
\]
Each nonempty fibre is a translate of $\rho(x)P$ for some
$\rho(x)\geq0$, since the inequalities give a lower bound for
each coordinate and an upper bound for their sum. Adding
$-u\Delta_p X$ before the transformation adds $-uX$ to each fibre.
Thus the coefficient of $u^m$ in the volume is
\[
 \binom nm V_n(P[n-m],-X[m])\int \rho(x)^{n-m}\,dx ,
\]
where the integral is over the base of the product after transformation.
The integral is independent of $X$. Comparing with $X=P$, and then
taking the coefficient of $\prod_{j=1}^p\lambda_j^{a_j}$, gives
\eqref{eq:B-slot}, since $V_n(P[n-m],-P[m])=\binom nm |P|$.

\paragraph{The loss due to an oblique cut.}
In these coordinates let $0<b_j\leq1$ and put
\[
 C=\conv\{0,b_1e_1,\ldots,b_ne_n\},\qquad
 F=\conv\{b_1e_1,\ldots,b_ne_n\}.
\]
Write $E_m(b)$ for the elementary symmetric polynomial of degree $m$
in $b=(b_1,\ldots,b_n)$, with $E_0=1$, and $\widehat b$ for the
list obtained by deleting one smallest entry. We claim that
\begin{equation}\label{eq:B-cuts}
 \Psi_m(C)=\frac{E_m(b)}{\binom nm},\qquad
 \Psi_m(C)-\Psi_m(F)=\frac{(\min_j b_j)E_{m-1}(\widehat b)}{\binom nm}.
\end{equation}
The latter difference is the loss in $\Psi_m$ on cutting off $C$.
Indeed, the segment argument proving \eqref{eq:valcut} applies to any
hyperplane cutting a convex set into two closed parts. The sum of
the values on the two parts equals the value on their union plus
the value on their common section, with the other slots held fixed.

For $a,u>0$, write $x_j^\pm=\max\{\pm x_j,0\}$. Then
\[
 x\in aP-uC\quad\Longleftrightarrow\quad
 \sum_j x_j^+\leq a,\qquad \sum_j x_j^-/b_j\leq u .
\]
Indeed, every decomposition $x=y-z$ with $y,z\geq0$ has
$y=x^++w$, $z=x^-+w$ for some $w\geq0$, and we may take $w=0$.
In the orthant with negative coordinates indexed by $J$ the volume is
\[
 \frac{a^{n-|J|}u^{|J|}}{(n-|J|)!\,|J|!}\prod_{j\in J}b_j .
\]
Summing over $|J|=m$ and comparing coefficients gives the first identity.

Suppose $b_n=\min_j b_j$. For fixed $x'=(x_1,\ldots,x_{n-1})$ put
$U=a-\sum_{j<n}x_j^+$ and $W=u-\sum_{j<n}x_j^-/b_j$.
The section of $aP-uF$ is empty unless $U,W\geq0$. Otherwise it is
\[
 [-b_nW,\,U-b_nW].
\]
Indeed, taking $y'=x'^+$ and $z'=x'^-$ gives this interval.
Adding $w_j\geq0$ to both coordinates $y_j,z_j$ for $j<n$ raises
the lower endpoint by $\sum_{j<n}(b_n/b_j)w_j$ and lowers the upper
one by $\sum_{j<n}(1-b_n/b_j)w_j$. Thus the section has length $U$,
just as for $aP-u\conv\{0,b_1e_1,\ldots,b_{n-1}e_{n-1}\}$.
By Fubini and the first identity with $b_n\downarrow0$ we obtain
$\Psi_m(F)=E_m(\widehat b)/\binom nm$, proving \eqref{eq:B-cuts}.

\paragraph{Controlling the size of the cuts.}
Return to the vertex coordinates of the simplex $P$ of \eqref{eq:B-volume}.
Any closed halfspace containing $A$ and excluding a point of $P$
has, after normalization, the form
\[
 \sum_{j\ne i}u_j x_j\geq a,\qquad
 0\leq u_j\leq1,\quad \max_{j\ne i}u_j=1,\quad 0<a<1 .
\]
Here $e_i$ is a vertex where the defining affine function is minimal.
Put $b_j=\min\{1,a/u_j\}$ for $j\ne i$, taking $b_j=1$ if $u_j=0$.
Then $\min b_j=a$ and $A\subseteq R=P\cap\{\sum_{j\ne i}x_j/b_j\geq1\}$.
Enlarge $A$ to $R$ in one slot of multiplicity $r$ and to $P$ in
all other slots. Writing $D(b)=(\min b_j)E_{r-1}(\widehat b)$,
we get by \eqref{eq:B-slot}, \eqref{eq:B-cuts} and monotonicity
\begin{equation}\label{eq:B-intercepts}
 \frac{D(b)}{\binom nr}=\frac{aE_{r-1}(\widehat b)}{\binom nr}
 =1-\Psi_r(R)\leq1-\frac{G(A)}{G(P)}
 =1-(1-t^r)\left(\frac{|A|}{|P|}\right)^p=O(t^r).
\end{equation}
The bound is uniform in the halfspace. In particular, take
$u_j=1$ and $a=1-\max_A x_i$ whenever this is positive.
All intercepts then equal $a$, so $(r/n)a^r=O(t^r)$. Hence by
\eqref{eq:B-ell} and \eqref{eq:B-distance},
\begin{equation}\label{eq:B-small}
 \ell=O(t),\qquad \bm(A,S_n)-1\leq\ell+O(t^2).
\end{equation}

We shall compare $A$ with a slightly larger body $L$ containing
almost all of each cap used below. Let $o$ be the centroid of $P$
and set
\[
 \xi=t^{1+(n-r)/(2n(r-1))},\quad
 P'=(1-\xi)P+\xi o,\quad L=\conv(A\cup P').
\]
We claim that
\begin{equation}\label{eq:B-fill}
 \frac{|L|-|A|}{|P|}=o(t^r).
\end{equation}
Indeed, for $x\in L\setminus A$ choose a halfspace as above strictly
separating $x$ from $A$. It must exclude a point of $P'$, all of
whose coordinates are at least $\xi/(n+1)$. Thus $a>\xi/(n+1)$.
Since $r\geq2$, a term of $aE_{r-1}(\widehat b)$ contains a largest
intercept and is at least $a^{r-1}\max b_j$. By \eqref{eq:B-intercepts},
\[
 x_j\leq b_j=O(t^r/\xi^{r-1})=O(t^{(n+r)/(2n)})\qquad(j\ne i).
\]
Thus $L\setminus A$ lies in the union of $n+1$ vertex neighbourhoods
of relative volume $O(t^{(n+r)/2})$ each. This proves \eqref{eq:B-fill}
since $r<n$.

\paragraph{Choosing the supporting halfspaces.}
Let $w=(w_{ij})_{0\leq i,j\leq n}$ range over nonnegative matrices
with zero diagonal and column sums one. Put
$g_i(w)=\min_{x\in A}\sum_{j\ne i}w_{ij}x_j$. We have
\begin{equation}\label{eq:B-minimax}
 \ell=\min_{p_i\in A}\max_w\sum_{i,j}w_{ij}(p_i)_j
     =\max_w\sum_{i=0}^n g_i(w).
\end{equation}
The first equality follows by maximizing separately in each column.
For the second, interchange the minimum and maximum by the minimax
theorem \cite[Theorem~3.4]{Sion}, then minimize separately in each
row. Both sets are compact and convex and the function is bilinear.

Fix $\eta>0$. Starting with a maximizing matrix, replace each
off-diagonal entry by $(w_{ij}+\eta)/(1+n\eta)$ and denote the
resulting matrix again by $w$. Put $g_i=g_i(w)$ and
$I=\{i:g_i\geq\eta t\}$. By nonnegativity of the coordinates on $A$,
\begin{equation}\label{eq:B-eta}
 \frac{\ell}{1+n\eta}-(n+1)\eta t\leq\sum_{i\in I}g_i\leq\ell .
\end{equation}
For $i\in I$ let $b_i=(b_{ij})_{j\ne i}$ with $b_{ij}=g_i/w_{ij}$.
Since $g_i\leq\ell=O(t)$, we have
$\eta t\leq b_{ij}\leq C_\eta t$. In particular, for fixed $\eta$
and small $t$, each of the halfspaces
\[
 H_i=\Bigl\{x:\sum_{j\ne i}x_j/b_{ij}\geq1\Bigr\}
\]
contains $A$ and cuts off a closed cap $C_i$ of $P$ at $e_i$, with
cutting face $F_i$. These caps are disjoint, since
$1-x_i\leq\max_j b_{ij}<1/3$ on $C_i$.

\paragraph{Adding the losses for the $s$ slots of multiplicity $r$.}
In what follows we let $t\downarrow0$ with $\eta$ fixed. We claim that
\begin{equation}\label{eq:B-transfer}
 \frac{s}{\binom nr}\sum_{i\in I}D(b_i)\leq t^r+o_\eta(t^r).
\end{equation}
Indeed, put $J=L\cap\bigcap_{i\in I}H_i$. Since $A\subseteq J\subseteq L$,
Godbersen's inequality for $L$, monotonicity and \eqref{eq:B-fill} give
\[
 \frac{G(L)-G(J)}{G(P)}
 \leq\frac{|L|^p-(1-t^r)|A|^p}{|P|^p}
 \leq t^r+p\frac{|L|-|A|}{|P|}=t^r+o(t^r).
\]
For a lower bound replace $L$ by $J$ one slot at a time in $G(L)$.
All differences are nonnegative. Retain the $s$ differences for which
the varying slot has multiplicity $r$. Denote by $\Phi(X)$ the value
of $G$ divided by $G(P)$ with $X$ in this slot, $J$ in the preceding
ones and $L$ in the remaining ones. By the valuation property used in
\eqref{eq:valcut},
\[
 \Phi(L)-\Phi(J)=\sum_{i\in I}
       \bigl(\Phi(C_i\cap L)-\Phi(F_i\cap L)\bigr).
\]
Indeed, when making the cuts successively, the preceding cuts leave
$C_i\cap L$ intact, since the caps are disjoint.

To estimate each summand put $\zeta=\xi(1+1/(\eta t))=o_\eta(1)$.
For $x\in C_i$ the point
$y=(1-\zeta)x+\xi o+(\zeta-\xi)e_i$ lies in $P'$ and satisfies
\[
 \sum_{j\ne i}y_j/b_{ij}\leq1-\zeta+\xi/(\eta t)\leq1.
\]
Thus $C_i\cap L$ contains a translate of $(1-\zeta)C_i$, and
$F_i\cap L$ is nonempty since $L$ also meets $H_i$.
The bodies in all other slots lie in $P$ and contain a translate of
$(1-\ell)P$ by \eqref{eq:B-distance}. Hence \eqref{eq:B-slot} gives
\[
 \Phi(C_i\cap L)\geq(1-\zeta)^r(1-\ell)^{pn-r}\Psi_r(C_i),
 \qquad
 \Phi(F_i\cap L)\leq\Psi_r(F_i).
\]
Since $\Psi_r(C_i)=E_r(b_i)/\binom nr=O_\eta(t^r)$, the loss from
the two prefactors is $o_\eta(t^r)$. By \eqref{eq:B-cuts} the
$i$th summand is therefore at least
$D(b_i)/\binom nr-o_\eta(t^r)$. Summing over the cuts and the
$s$ retained slots proves \eqref{eq:B-transfer}.

\paragraph{Recovering the distance from the cuts.}
It remains to show that
\begin{equation}\label{eq:B-weighted}
 \sum_{i\in I}D(b_i)\geq\binom{n-1}{r-1}
                      \left(\sum_{i\in I}g_i\right)^r .
\end{equation}
For each row put $M_i=\max_{j\ne i}w_{ij}$ and
$Q_i=\sum_{j\ne i}w_{ij}-M_i$. For $i\in I$ delete a column $j_i$
at which the maximum is attained. Then
\[
 D(b_i)=\frac{g_i^r}{M_i}E_{r-1}\bigl((1/w_{ij})_{j\ne i,j_i}\bigr)
 \geq\binom{n-1}{r-1}\frac{g_i^r}{M_i}
                   \left(\frac{n-1}{Q_i}\right)^{r-1}.
\]
Indeed, each reciprocal occurs in the proportion $(r-1)/(n-1)$
of the products. Apply the arithmetic--geometric mean inequality
first to the products and then to the $n-1$ remaining weights.

Choose $h$ with $M_h=M=\max_i M_i$. Column $h$ gives
$\sum_{i\ne h}M_i\geq1$, so $\sum_i Q_i\leq n-M$. Thus
\[
 \sum_i M_i^{1/(r-1)}\frac{Q_i}{n-1}
 \leq M^{1/(r-1)}\frac{n-M}{n-1}\leq1,
\]
since the middle expression is increasing for $0\leq M\leq1$.
H\"older's inequality now gives
\[
 \left(\sum_{i\in I}g_i\right)^r
 \leq\left(\sum_{i\in I}\frac{g_i^r}{M_i}
               \left(\frac{n-1}{Q_i}\right)^{r-1}\right)
     \left(\sum_{i\in I}M_i^{1/(r-1)}\frac{Q_i}{n-1}\right)^{r-1},
\]
proving \eqref{eq:B-weighted}. Combining this with
\eqref{eq:B-transfer} yields
\[
 \frac{sr}{n}\left(\sum_{i\in I}g_i\right)^r\leq t^r+o_\eta(t^r).
\]
It follows from \eqref{eq:B-eta} and \eqref{eq:B-small} that
\[
 \limsup_{t\downarrow0}\frac{\bm(A,S_n)-1}{t}
 \leq (1+n\eta)\left(\left(\frac{n}{sr}\right)^{1/r}+(n+1)\eta\right).
\]
Letting $\eta\downarrow0$ proves the upper bound in \eqref{eq:local}.

\paragraph{Sharpness for every $r$.}
Take $P=\conv\{0,e_1,\ldots,e_n\}$, $F=\conv\{e_1,\ldots,e_n\}$ and
$A_t=\conv(F\cup tF)$ as in IV/H/. Here $0<t<1/2$ denotes the depth of
the cut. Taking all $b_j=1$ in \eqref{eq:B-cuts} gives
$\Psi_m(F)=1-m/n$. Apply \eqref{eq:valcut} in every slot. The term
with no $F$ contributes $\prod_i(1-t^{a_i})$ to $G(A_t)/G(P)$.
The terms with just one $F$ contribute
$\sum_i t^{a_i}(1-a_i/n)\prod_{j\ne i}(1-t^{a_j})$ by \eqref{eq:B-slot}.
All terms with at least two copies of $F$ are $O(t^{2r})$.
Since $|A_t|=(1-t^n)|P|$ and $r<n$, we get
\begin{equation}\label{eq:B-depth}
 \delta^{(p)}_{\ap}(A_t)
 =1-\frac{G(A_t)}{(1-t^n)^pG(P)}
 =\frac{sr}{n}t^r+O(t^{r+1}).
\end{equation}

We finally sharpen the distance estimate of IV/H/ for this family.
Suppose $T\subseteq A_t\subseteq-hc+(1+h)T$ for a simplex $T$.
It suffices to consider $0<h<t$. Comparing support functions in
$T\subseteq-hc+(1+h)T$ gives $c\in T$. Put
$\sigma(x)=\sum_{i=1}^n x_i$, so $t\leq\sigma(x)\leq1$ on $A_t$.
For each $i=1,\ldots,n$, the point $(e_i+hc)/(1+h)$ lies in $T$.
Thus some vertex $p_i$ of $T$ has $(p_i)_i\geq1/(1+h)$.
These vertices are distinct, since two such coordinates would sum
to more than one. Denote the remaining vertex by $p_0$.

For each $i$ choose $j\ne i$ in $\{1,\ldots,n\}$. The point
$y=(te_j+hc)/(1+h)$ lies in $T$ and satisfies
$\sigma(y)\leq(t+h)/(1+h)$. Since $\sigma(p_k)\geq1/(1+h)$ for
$k\geq1$, the coefficient of $p_0$ in $y$ is at least $1-t-h$.
All coordinates are nonnegative, so
\[
 \frac{hc_i}{1+h}=y_i\geq(1-2t)(p_0)_i .
\]
Summing in $i$ gives $h\geq(1-2t)\sigma(p_0)\geq(1-2t)t$.
Hence $\bm(A_t,S_n)-1\geq t-2t^2$. Together with
\eqref{eq:B-depth} this proves the reverse inequality in
\eqref{eq:local} and completes the proof of Theorem~\ref{thm:local}.
\hfill$\square$

\section{Relative first variation via lattice point counts}\label{sec:lattice}
We give a proof of Theorem~\ref{thm:rel} of IV/B/ which does not
require algebraic geometry. Keep the notation of that theorem,
write $\mathcal C=(C_1,\ldots,C_{N-r})$ and take
$W=V_N(\,\cdot\,,\ldots,\,\cdot\,,\mathcal C)$, since the positive
factor cancels. If $W(L,\mathcal L)=0$, \eqref{eq:rel} follows by
monotonicity. Otherwise put
\[
 x=\frac{W(K,\mathcal L)}{W(L,\mathcal L)}\in[0,1].
\]
Since $1-(1-x)^r=r\int_0^x(1-t)^{r-1}\,dt$, dividing \eqref{eq:rel}
by $W(L,\mathcal L)$ and raising both sides to the power $r$ gives
the equivalent inequality
\begin{equation}\label{eq:C-integral}
 W(K[r])\leq r\,W(L,K[r-1])\int_0^x(1-t)^{r-1}\,dt .
\end{equation}
We may assume $x<1$, the case $x=1$ following from $K\subseteq L$.

We shall count lattice points in translates of $mK$, taking into
account one polynomial relation for each of the $N-r$ fixed arguments.
The average dimension grows as $m^r$. After $j$ divisions by the
polynomial associated with $L$, the next division decreases this
average by at most $O((m-j)^{r-1})$. The role of the tests
$L_1,\ldots,L_{r-1}$ is to show that at most $\lfloor mx\rfloor$
successive divisions are possible for a nonzero element.
This will give the integral in \eqref{eq:C-integral} as a limit of sums.

\paragraph{Reduction to lattice polytopes.}
It suffices to work with full-dimensional lattice polytopes having
the same normal fan. Indeed, approximate all sets by rational
polytopes, replacing the approximant to $L$ by its convex hull with
the approximant to $K$. Let $P$ be the sum of all the approximants
and a full-dimensional rational cube. Add the same small positive
rational multiple of $P$ to each approximant. This preserves inclusion
and gives them all the normal fan of $P$, since the fan of a sum
is the common refinement of the fans of the summands. We can make
the additional Hausdorff error arbitrarily small. Clear denominators
by a common dilation, which leaves \eqref{eq:rel} unchanged.
The general case will follow by continuity.

\paragraph{Polynomials and their supports.}

For $v\in\mathbb Z^d$ write $X^v=X_1^{v_1}\cdots X_d^{v_d}$.
A Laurent polynomial is a finite linear combination of these monomials.
Its support consists of the exponents with nonzero coefficient.
For bounded $H\subseteq\R^d$ let $[H]$ be the space of such polynomials
supported in $H$. Thus
\begin{equation}\label{eq:span}
 \dim[H]=\#(H\cap\mathbb Z^d),\qquad [H]\,[D]\subseteq[H+D],
\end{equation}
where the inclusion concerns products. A choice of basis
gives the same notation for any lattice.

A lattice polytope is a convex hull of finitely many lattice points.
For a list $\mathcal P=(P_1,\ldots,P_q)$ of nonempty lattice polytopes introduce
one relation for each occurrence of a polytope,
\begin{equation}\label{eq:poly}
 f_i=\sum_{v\in P_i\cap\mathbb Z^d} a_{iv}X^v .
\end{equation}
All $a_{iv}$ are distinct indeterminates, also when some $P_i$
coincide. The coefficient field $F$
is the field of rational functions in them over $\mathbb Q$. Additional
independent indeterminates may be included. Put
\[
 R_{\mathcal P}=F[X_1^{\pm1},\ldots,X_d^{\pm1}]/(f_1,\ldots,f_q).
\]
Thus two
polynomials represent the same element if their difference is a sum
$\sum_i f_i b_i$ with Laurent polynomials $b_i$. Denote the image
of $[H]$ by $R_{\mathcal P}[H]$, and put
\[
 D_{\mathcal P}(H)=\dim_F R_{\mathcal P}[H].
\]
Adjoining independent indeterminates to the coefficient field alone
does not change these dimensions, since one can clear denominators
and compare coefficients in any linear relation.

\begin{lemma}[Cancellation]\label{lem:cancel}
\leavevmode
\begin{enumerate}
\setlength{\itemsep}{1pt}\setlength{\parskip}{0pt}
\item The ring $R_{\mathcal P}$ is either zero or has no zero divisors.
A polynomial of the form \eqref{eq:poly} with its own independent
coefficients acts by injective multiplication before its relation is
imposed.
\item Suppose that further polytopes are appended to $\mathcal P$, and
their coefficient symbols are introduced only at this stage.
If the resulting ring is nonzero, the map from the old ring into
the new one is injective.
\end{enumerate}
\end{lemma}

\begin{proof}
First allow polynomial dependence on the symbols $a_{iv}$. Choose
one lattice point $v_i$ in each $P_i$. Since $X^{v_i}$ is invertible,
the equation $f_i=0$ simply eliminates one variable,
\[
 a_{iv_i}=-\sum_{v\ne v_i}a_{iv}X^{v-v_i}.
\]
This leaves a polynomial ring in the other symbols
over the Laurent polynomial ring in $X$. It has no zero divisors.
Passing to rational functions in the original symbols amounts to
inverting the images of their nonzero polynomial denominators.
If one such image vanishes, the quotient is zero. Otherwise it is
a ring of fractions without zero divisors. A polynomial with fresh symbols
is nonzero in the latter ring, since its distinct symbols have
invertible monomial coefficients. This proves the first assertion.

For the second assertion the old ring is nonzero, since it maps
to the new ring by a map preserving the multiplicative identity.
Start with the old ring, adjoin the new
symbols and eliminate one of them per new equation in exactly the
same way. This gives a polynomial ring over the old ring. Passing
to fractions preserves the old ring injectively whenever the
resulting ring is nonzero.
\end{proof}

\paragraph{Division with prescribed support.}
For a polytope $H$ and $u\ne0$, denote by $H^u$ its exposed face
with outer normal $u$. If $H=G+P$ write $H\ominus P=G$, which is
well defined since $h_G=h_H-h_P$. Recall that $(G+P)^u=G^u+P^u$.
For polytopes with the same normal fan, corresponding facets,
translated into $u^\perp$, also have the same normal fan there.
Indeed, the face of a facet exposed by $v\in u^\perp$ is the face
of the original polytope exposed by $u+\varepsilon v$ for all
sufficiently small $\varepsilon>0$.

In the next lemma we work over the same field throughout, including
the coefficients of $f_q$ even before imposing $f_q=0$. We allow
arbitrary real translates of $T$, as needed for averaging, and
place no restriction on the length of the list.

\begin{lemma}\label{lem:divide}
Let $P_1,\ldots,P_q$ be full-dimensional lattice polytopes with the
same normal fan. Let $T$ be a full-dimensional polytope with that fan,
with arbitrary real vertices. For $q=0$ there is no fan condition.
Put $H=T+P_1+\cdots+P_q$. If $p\in[H]$ and
$p=\sum_{i=1}^q f_i b_i$ for some Laurent polynomials $b_i$, there is
such a representation satisfying
\begin{equation}\label{eq:controlled}
 b_i\in[H\ominus P_i]\quad(1\leq i\leq q).
\end{equation}
For $q\geq1$ put $\mathcal P'=(P_1,\ldots,P_{q-1})$. Then for $g\in R_{\mathcal P'}$,
\begin{equation}\label{eq:divide}
 f_qg\in R_{\mathcal P'}[H]\quad\Longrightarrow\quad
 g\in R_{\mathcal P'}[H\ominus P_q].
\end{equation}
\end{lemma}

\begin{proof}
We prove both assertions by induction on $d$ and for each $d$
by induction on $q$. For $d=0$ the ring before imposing any relation is the field
$F$, and each $f_i$ is a nonzero scalar. For $q=0$ there is nothing
to prove.
Assume $d,q\geq1$. We first prove \eqref{eq:divide}. Choose a
representative $p\in[H]$ of $f_qg$, and any representative $b$ of
$g$. Put $G=H\ominus P_q$.

\emph{Expanding the polytope.}
Choose a translate $D$ of $T$ with the origin in its interior, and set
$G_t=G+tD$, $H_t=G_t+P_q$ for $t\geq0$. We can choose $D$ so that at any positive time at most one
facet of $G_t$ contains a lattice point. To see this, use primitive integral outer normals $u$, that
is, integral vectors whose coordinates have greatest common divisor
one. The possible positive times for the facet with normal $u$ are
\[
 \frac{\ell-h_G(u)}{h_T(u)-\langle u,z\rangle},
 \qquad D=T-z,\quad z\in\operatorname{int}T,\quad
 \ell\in\mathbb Z,\quad \ell>h_G(u).
\]
Equality of two such times for distinct normals imposes a proper
affine hyperplane condition on $z$, since both numerators are
positive and the normals are not positive multiples. Exclude these
countably many hyperplanes. In every bounded interval there are
only finitely many of the indicated times.

\emph{Removing one layer.}
Let $t$ be the least nonnegative number with $\operatorname{supp} b\subseteq G_t$.
If $t=0$ we are done. Otherwise some term of $b$ lies on the facet
of $G_t$ with the unique normal $u$ just described. Since
$p-f_q b\in[H_t]$ represents zero modulo the first $q-1$ relations,
induction on $q$ gives
\[
 p-f_q b=\sum_{i<q} f_i b_i,\qquad
 b_i\in[H_t\ominus P_i].
\]
Here the residual summand is $T+tD+P_q$. Retain the terms at height
$h_{H_t}(u)$ in direction $u$. The polynomial $p$ has none because
$h_{H_t}(u)>h_H(u)$. In each product only terms on the two
corresponding supporting planes can contribute. With superscript
$u$ indicating precisely these terms, we obtain
\begin{equation}\label{eq:layer}
 -f_q^u b^u=\sum_{i<q} f_i^u b_i^u .
\end{equation}

This is an identity in one lower dimension after translations.
In detail, choose $w\in\mathbb Z^d$ with $\langle u,w\rangle=1$. Translate
each layer of integral height $\ell$ by $-\ell w$, or equivalently
multiply its polynomial by $X^{-\ell w}$. The heights add in products,
so \eqref{eq:layer} is preserved. The height of $G_t^u$ is integral
because it contains a term of $b$. Those of the $P_i^u$ are integral
as well. Thus all the translated polynomials use the lattice
$\mathbb Z^d\cap u^\perp$. Each $f_i^u$ has independent coefficients at
all lattice points of the translated facet.

The symbols off these facets remain independent indeterminates. By Lemma~\ref{lem:cancel}, $f_q^u$
cancels modulo the earlier facet relations. Hence $b^u$ belongs to the ideal
generated by $f_i^u$ for $i<q$. Apply the representation assertion in dimension $d-1$
to the translated face of
\[
 G_t^u=(T+tD)^u+\sum_{i<q}P_i^u .
\]
The residual face has integral height by subtraction and may have
real vertices. Translating back gives
\[
 b^u=\sum_{i<q} f_i^u e_i,\qquad
 \operatorname{supp} e_i\subseteq (G_t\ominus P_i)^u .
\]
Replace $b$ by $b-\sum_{i<q} f_i e_i$. This represents the same $g$,
has support in $G_t$ and has no term on $G_t^u$. All its remaining
terms are interior to $G_t$ by the choice of $D$. Since there are finitely many terms and all facet offsets
depend continuously on $t$, the least required $t$ strictly decreases. Only finitely many positive layer
times occur below the starting value, so this gives
\eqref{eq:divide}.

\emph{Completing the induction.}
In an unrestricted representation $p=\sum_i f_i b_i$ use
\eqref{eq:divide} on the class of $b_q$ modulo the preceding
relations. It gives a new $b_q$ supported in $H\ominus P_q$.
The remainder $p-f_q b_q$ is supported in $H$ and belongs to the
first $q-1$ relations. Induction on $q$, now with residual summand $T+P_q$,
gives \eqref{eq:controlled} for the remaining multipliers.
\end{proof}

\paragraph{Recovering mixed volumes by averaging.}

Continue with the notation of Lemma~\ref{lem:divide}, now with
$d=N$ and $0\leq q\leq N$. Put $P_I=\sum_{i\in I}P_i$ for
$I\subseteq\{1,\ldots,q\}$, with $P_\varnothing=\{0\}$.
For a polytope $U$ define the translation average
\[
 \overline D_{\mathcal P}(U)=\int_{[0,1)^N}D_{\mathcal P}(U+z)\,dz .
\]
Multiplication by a monomial is invertible, so the integrand is
periodic under lattice translations. On the unit cube only finitely
many lattice points can occur in $U+z$, and their membership is a
Borel condition.

\begin{proposition}\label{pr:rank}
For $H=T+P_1+\cdots+P_q$ as in Lemma~\ref{lem:divide},
\begin{align}
 D_{\mathcal P}(H)&=\sum_{I\subseteq\{1,\ldots,q\}}
 (-1)^{q-|I|}\#\big((T+P_I)\cap\mathbb Z^N\big),\label{eq:rank}\\
 \overline D_{\mathcal P}(H)&=\sum_{I\subseteq\{1,\ldots,q\}}
 (-1)^{q-|I|}|T+P_I|_N.\label{eq:av}
\end{align}
In particular, $R_{\mathcal P}$ is nonzero. If $U$ is full-dimensional
with the same fan, then for $q<N$ and $m\to\infty$,
\begin{equation}\label{eq:lead}
 \overline D_{\mathcal P}(mU)=
 \frac{N!}{(N-q)!}V_N(U[N-q],\mathcal P)m^{N-q}
       +O(m^{N-q-1}).
\end{equation}
For $q=N-1$ and any polytope $Y$ with the same fan one has the
exact identity
\begin{equation}\label{eq:degree}
 \overline D_{\mathcal P}(H+Y)-\overline D_{\mathcal P}(H)=N!\, V_N(Y,\mathcal P).
\end{equation}
\end{proposition}

\begin{proof}
Work over the same field throughout. For $q>0$ the map
$R_{\mathcal P'}[H]\to R_{\mathcal P}[H]$ imposing $f_q=0$ is onto. Its kernel is precisely
$f_q R_{\mathcal P'}[H\ominus P_q]$ by \eqref{eq:divide} and \eqref{eq:span}.
Multiplication by $f_q$ is injective by Lemma~\ref{lem:cancel}.
Consequently
\[
 D_{\mathcal P}(H)=D_{\mathcal P'}(H)-D_{\mathcal P'}(H\ominus P_q).
\]
Iteration yields \eqref{eq:rank}. For every bounded polytope $Y$,
\[
 \int_{[0,1)^N}\#((Y+z)\cap\mathbb Z^N)\,dz
 =\sum_{v\in\mathbb Z^N}\int_{[0,1)^N}\mathbf 1_Y(v-z)\,dz=|Y|_N
\]
by the tiling with translated cubes. This proves \eqref{eq:av}.

In the volume polynomial $|T+\sum_i t_iP_i|_N$, the alternating
sum in \eqref{eq:av} retains just the terms containing every $t_i$,
evaluated at $t_i=1$. All coefficients are nonnegative and the term
with each $t_i$ occurring once equals
\[
 \frac{N!}{(N-q)!} V_N(T[N-q],P_1,\ldots,P_q)>0 .
\]
This proves nonvanishing. If $q=N-1$, only this term depends on
$T$, and it is linear in $T$, giving \eqref{eq:degree}.

For all sufficiently large $m$ we may write
$mU=T_m+P_1+\cdots+P_q$ with $T_m$ of the same fan. Indeed,
$m h_U-\sum_i h_{P_i}$ is linear on each cone of the fan.
Across each wall the slope of $h_U$ increases strictly along a
transverse line. There are finitely many walls, so the same holds
for this difference for large $m$. It is therefore a convex
homogeneous piecewise linear function with the prescribed fan,
hence the support function of $T_m$. In the term displayed above,
substituting $h_{T_m}=m h_U-\sum_i h_{P_i}$ for $h_T$ gives the leading
term of \eqref{eq:lead} by multilinearity. All other terms involve
at most $N-q-1$ copies of $T_m$ and are $O(m^{N-q-1})$.
\end{proof}

For related lattice point counts see \cite{HJST}. For a related
support statement with $N$ equations and a vanishing condition at
their common zeros see \cite[Theorem~4.2]{Sop}.

\begin{proof}[Proof of Theorem~\ref{thm:rel}]
For now, use only the symbols of $\mathcal C$ and $L$ in the
coefficient field. Write $f_L$ for the polynomial of $L$ in
\eqref{eq:poly}. It acts by multiplication in $R_{\mathcal C}$,
and we impose $f_L=0$ in $R_{\mathcal C,L}$.

\emph{Successive divisions.}
For a large integer $m$ put $k=\lfloor mx\rfloor+1$, so $k>mx$,
$k/m\to x$ and $m-k\to\infty$. For $z\in\R^N$ and $0\leq j\leq k$ set
\[
 E_j=\{g\in R_{\mathcal C}: f_L^j g\in R_{\mathcal C}[mK+z]\}.
\]
Thus $E_0=R_{\mathcal C}[mK+z]$. We claim that
\begin{equation}\label{eq:smaller}
 E_j\subseteq R_{\mathcal C}[(m-j)K+z].
\end{equation}
Indeed, if $j\geq1$ and $g\in E_j$, then $f_L g\in E_{j-1}$ has,
by induction, a representative in $(m-j+1)K+z\subseteq(m-j)K+L+z$.
Apply \eqref{eq:divide} with the list $(\mathcal C,L)$.
This is legitimate for all $j\leq k$ since $m-k\to\infty$, so
$(m-j)K$ has the $C_i$ as summands with a residual polytope of
the same fan, as in the proof of Proposition~\ref{pr:rank}.

For $0\leq j<k$ consider the map $E_j\to R_{\mathcal C,L}$ imposing $f_L=0$.
Its kernel is $f_L E_{j+1}$ by the definition of $E_{j+1}$.
Its image has dimension at most $D_{\mathcal C,L}((m-j)K+z)$ by
\eqref{eq:smaller}. Hence injectivity of multiplication gives
\begin{equation}\label{eq:recur}
 \dim E_j-\dim E_{j+1}\leq D_{\mathcal C,L}((m-j)K+z).
\end{equation}

\emph{How the tests bound the number of divisions.}
We prove the implication
\begin{equation}\label{eq:test}
 E_k\ne\{0\}\quad\Longrightarrow\quad
 kW(L,\mathcal L)\leq mW(K,\mathcal L).
\end{equation}
Let $0\ne g\in E_k$. Introduce new independent symbols and impose
the $r-1$ relations for the tests over the enlarged coefficient field.
Write $\mathcal P=(\mathcal C,\mathcal L)=(P_1,\ldots,P_{N-1})$.
By Proposition~\ref{pr:rank}, $R_{\mathcal P}$ is nonzero.
Since $g$ was chosen \emph{before} introducing the test symbols,
Lemma~\ref{lem:cancel} shows that it remains nonzero and acts by
injective multiplication in $R_{\mathcal P}$.

Put $H=K+\sum_{i=1}^{N-1}P_i$. We claim that for every $w\in\R^N$,
\begin{equation}\label{eq:inject}
 g\,R_{\mathcal P}[H+kL+w]\ \subseteq\ R_{\mathcal P}[H+mK+z+w].
\end{equation}
To verify this, take a lattice point $v\in H+kL+w$.
Since $f_L^k g$ has a representative in $mK+z$, the element
$f_L^k gX^v$ has one in $H+kL+mK+z+w$. Divide $k$ times using
\eqref{eq:divide} with the list $(\mathcal P,L)$, removing one summand
$L$ at a time. The polynomial $f_L$
still has independent coefficients relative to $\mathcal P$, even though
$g$ may involve these coefficients. Before each division the support bound is
$H+iL+mK+z+w$ for some $1\leq i\leq k$, with residual summand
$(m+1)K+(i-1)L+z+w$ of the common fan. This gives
$gX^v\in R_{\mathcal P}[H+mK+z+w]$. Linearity proves \eqref{eq:inject}.

By injectivity of multiplication by $g$, comparing dimensions in
\eqref{eq:inject} and averaging over $w$ in the unit cube gives
\[
 \overline D_{\mathcal P}(H+kL)\leq\overline D_{\mathcal P}(H+mK).
\]
Here the fixed shift $z$ disappears by periodicity. Subtracting
$\overline D_{\mathcal P}(H)$ on both sides and using \eqref{eq:degree} gives
\[
 N!\, k V_N(L,\mathcal P)\leq N!\, m V_N(K,\mathcal P),
\]
which is \eqref{eq:test}. Since $k/m>x$, we conclude that
$E_k=\{0\}$ for every $z$.

\emph{Summation.}
Sum \eqref{eq:recur} and then integrate over $z$ in the unit cube.
This gives
\[
 \overline D_{\mathcal C}(mK)
 \leq\sum_{j=0}^{k-1}\overline D_{\mathcal C,L}((m-j)K).
\]
The two lists have lengths $N-r$ and $N-r+1$. By \eqref{eq:lead},
\[
 \frac{N!}{r!} W(K[r])\,m^r
 \leq \frac{N!}{(r-1)!} W(L,K[r-1])
       \sum_{j=0}^{k-1}(m-j)^{r-1}+O(m^{r-1}).
\]
Indeed, there are at most $m$ errors of order $O(m^{r-2})$ on the
right. Divide by $N!m^r/r!$ and use
\[
 \frac1m\sum_{j=0}^{k-1}(1-j/m)^{r-1}
 \longrightarrow \int_0^x(1-t)^{r-1}\,dt .
\]
This proves \eqref{eq:C-integral}, and hence \eqref{eq:rel}.
\end{proof}

\newpage

\newgeometry{
  left=26mm,
  right=26mm,
  top=18mm,
  bottom=18mm,
  headheight=14pt
}

\begingroup
\small
\setlength{\parskip}{0pt}

\endgroup

\bigskip
{\footnotesize
\noindent\textsc{Daniel Hug}, Institute of Stochastics,
Karlsruhe Institute of Technology (KIT), 76128 Karlsruhe, Germany.\\
\textit{Email:} \href{mailto:daniel.hug@kit.edu}{daniel.hug@kit.edu}\\

\textsc{Maud Szusterman}, Centre Math\'ematique Laurent Schwartz,
\'Ecole Polytechnique, France.\\
\textit{Email:} \href{mailto:maud.szusterman@polytechnique.edu}
{maud.szusterman@polytechnique.edu}
\par}

\end{document}